\documentclass[oneside,11pt]{article}

\usepackage{arxivpaper}
\usepackage{bm}
\usepackage{url}
\usepackage{ifthen}
\usepackage{xspace}
\usepackage{multicol}

\newcommand{\zero}{\boldsymbol{0}}
\newcommand{\bx}{\boldsymbol{x}}
\newcommand{\by}{\boldsymbol{y}}
\newcommand{\bz}{\boldsymbol{z}}
\newcommand{\bv}{\boldsymbol{v}}
\newcommand{\bs}{\boldsymbol{s}}
\newcommand{\bu}{\boldsymbol{u}}
\newcommand{\bxi}{\boldsymbol{\xi}}

\newcommand{\bga}{\boldsymbol{\gamma}}

\newcommand{\be}{\boldsymbol{e}}
\newcommand{\bX}{\boldsymbol{X}}
\newcommand{\bZ}{\boldsymbol{Z}}
\newcommand{\bS}{\boldsymbol{S}}
\newcommand{\bV}{\boldsymbol{V}}
\newcommand{\bU}{\boldsymbol{U}}
\newcommand{\bI}{\boldsymbol{I}}

\newcommand{\bmu}{\boldsymbol{\mu}}
\newcommand{\bnu}{\boldsymbol{\nu}}
\newcommand{\btheta}{\boldsymbol{\theta}}
\newcommand{\bW}{\boldsymbol{W}}
\newcommand{\bY}{\boldsymbol{Y}}

\newcommand{\N}{\mathbb{N}}
\newcommand{\R}{\mathbb{R}}
\newcommand{\DeltaS}{\Delta^{p-1}}

\newcommand{\bB}{\boldsymbol{B}}
\newcommand{\bA}{\boldsymbol{A}}
\newcommand{\bD}{\boldsymbol{D}}
\newcommand{\bM}{\boldsymbol{M}}
\newcommand{\bN}{\boldsymbol{N}}
\newcommand{\bP}{\boldsymbol{P}}
\newcommand{\bT}{\boldsymbol{T}}
\newcommand{\ba}{\boldsymbol{a}}
\newcommand{\bb}{\boldsymbol{b}}
\newcommand{\bw}{\boldsymbol{w}}
\newcommand{\bone}{\boldsymbol{1}}
\newcommand{\bbeta}{\boldsymbol{\beta}}
\newcommand{\bpsi}{\boldsymbol{\psi}}
\newcommand{\bphi}{\boldsymbol{\phi}}
\newcommand{\bcalI}{\boldsymbol{\mathcal{I}}}

\newcommand{\rd}{\mathrm{d}}

\newcommand{\defin}{:=}
\newcommand{\indef}{=:}

\newcommand{\bmm}{\bm{m}}

\newcommand{\Sp}{\smash{\mathbb{S}^{p-1}}}
\newcommand{\Spp}{\smash{\mathbb{S}^{p-1}_{+}}}
\newcommand{\Spps}{\smash{\mathbb{S}^{p-1}_{++}}}
\newcommand{\Rpp}{\smash{\mathbb{R}^{p}_{+}}}
\newcommand{\Rpps}{\smash{\mathbb{R}^{p}_{++}}}
\newcommand{\spm}{\sigma_{p-1}}

\newcommand{\Prob}[1]{\mathrm{P}\left[#1\right]}
\newcommand{\Probs}[1]{\mathrm{P}[#1]}

\title{The folded von Mises--Fisher distribution}
\author{Eduardo Garc\'ia-Portugu\'es\aff{1,*} and Jose Guardiola\aff{2}}
\affiliations{%
  \footnotetext[1]{Department of Statistics, Universidad Carlos III de Madrid (Spain).}%
  \footnotetext[2]{Department of Mathematics and Statistics, Texas A\&M University--Corpus Christi (USA).}%
  {\footnotetext{Corresponding author. e-mail: \href{mailto:edgarcia@est-econ.uc3m.es}{edgarcia@est-econ.uc3m.es}.}}%
}

\begin{document}

\ifmain

\maketitle

\begin{abstract}
  We study the distribution on the nonnegative orthant of the hypersphere obtained by applying a componentwise absolute-value transformation to a von Mises--Fisher distribution. The resulting distribution, known as the folded von Mises--Fisher distribution, has a closed-form density and normalizing constant, hence likelihood-based inference is direct. We derive the maximum-likelihood theory, model properties, such as mode and highest density regions, and computationally convenient formulae for the $L^2$ distance and the Kullback--Leibler divergence. A square-root transformation maps the model to an equally tractable distribution for compositional data and motivates a score test of uniformity on the orthant. On text corpora and compositional datasets, mixtures of folded von Mises--Fisher distributions have a better or equal fit than von Mises--Fisher mixtures, renormalized to the orthant or not, and much smaller prediction regions.
\end{abstract}
\printkeywords

%-----------------------------------------------%
\section{Introduction}
\label{sec:intro}
%-----------------------------------------------%

The von Mises--Fisher (vMF) distribution, denoted $\mathrm{vMF}(\bmu,\kappa)$, is the most widely used distribution on the hypersphere $\Sp\defin\{\bx\in\R^p:\|\bx\|=1\}$, $p\geq2$. Its density, with respect to the surface measure $\spm$ on $\Sp$, for a mean direction $\bmu\in\Sp$ and a concentration $\kappa\geq0$, is
\begin{align}
  f_{\mathrm{vMF}}(\bx;\bmu,\kappa)\defin c_{\mathrm{vMF},p}(\kappa)e^{\kappa\bx^\top\bmu},\qquad c_{\mathrm{vMF},p}(\kappa)\defin\frac{\kappa^{p/2-1}}{(2\pi)^{p/2}I_{p/2-1}(\kappa)},\label{eq:vmf}
\end{align}
where $I_\nu$ denotes the modified Bessel function of the first kind and order $\nu$. Throughout, $\omega_{p-1}\defin2\pi^{p/2}/\Gamma(p/2)$ denotes the surface area of $\Sp$. In \eqref{eq:vmf}, $\kappa=0$ yields the uniform distribution on $\Sp$, with $c_{\mathrm{vMF},p}(0)\defin1/\omega_{p-1}$ by continuous extension.

If $\bZ\sim\mathrm{vMF}(\bmu,\kappa)$, then the random vector $\bX\defin|\bZ|$, with the absolute value applied componentwise, is supported on the nonnegative orthant $\Spp\defin\{\bx\in\R^p:\|\bx\|=1,\,\bx\geq\zero\}$. We refer to the distribution of $\bX$ as the \emph{folded von Mises--Fisher distribution}, and denote it by $\mathrm{vMF}_+(\bmu,\kappa)$. Writing $\bS\defin\operatorname{sign}(\bZ)$, so that $\bZ=\bS\odot\bX$ with $\odot$ the Hadamard product, $f_{\mathrm{vMF}}(\bs\odot\bx;\bmu,\kappa)$ is the joint density of $(\bX,\bS)$ and folding discards the signs $\bS$. With respect to the surface measure on $\Spp$, the many-to-one absolute-value transformation gives
\begin{align}
  f_{\mathrm{vMF}_+}(\bx;\bmu,\kappa)=\sum_{\be\in\{-1,1\}^p}f_{\mathrm{vMF}}(\be\odot\bx;\bmu,\kappa)=\sum_{\be\in\{-1,1\}^p}f_{\mathrm{vMF}}(\bx;\be\odot\bmu,\kappa).\label{eq:absvmfsum}
\end{align}
Factorizing the sign sum in \eqref{eq:absvmfsum} yields
\begin{align}
  f_{\mathrm{vMF}_+}(\bx;\bmu,\kappa)=&\;c_{\mathrm{vMF},p}(\kappa)\sum_{\be\in\{-1,1\}^p}\prod_{j=1}^p\exp\{\kappa e_j\mu_jx_j\}\nonumber\\
  =&\;2^pc_{\mathrm{vMF},p}(\kappa)\prod_{j=1}^p\cosh(\kappa\mu_jx_j).\label{eq:absvmf2}
\end{align}
Expression \eqref{eq:absvmf2} is far cheaper to evaluate than \eqref{eq:absvmfsum}, especially for large $p$: the former is $O(p)$, while the latter is $O(2^p)$. In addition, since $\cosh(0)=1$, the product in \eqref{eq:absvmf2} can be straightforwardly adapted to efficiently deal with high-dimensional sparse data, such as text corpora (Section~\ref{sec:application}).

Expression \eqref{eq:absvmf2} also shows that the density depends on $(\bmu,\kappa)$ only through $|\kappa\bmu|$. Taking $\bmu\in\Spp$, as we do henceforth, it depends only on $\bxi\defin\kappa\bmu\in\Rpp$, where $\Rpp\defin[0,\infty)^p$, with $\kappa=\|\bxi\|$ and $\bmu=\bxi/\|\bxi\|$ recovered from $\bxi$ in the nonuniform case. Writing
\begin{align}
  f_{\mathrm{vMF}_+}(\bx;\bxi)=2^pc_{\mathrm{vMF},p}(\|\bxi\|)\prod_{j=1}^p\cosh(\xi_jx_j),\label{eq:absvmfxi}
\end{align}
we use $(\bmu,\kappa)$ and $\bxi$ parametrizations interchangeably in the paper, favoring $\bxi$, free of the unit-norm constraint on $\bmu$, for likelihood theory. Direction parameters in $\Spps\defin\{\bx\in\R^p:\|\bx\|=1,\,\bx>\zero\}$ correspond to $\bxi$ in the open orthant $\Rpps\defin(0,\infty)^p$.

Since $\log\cosh(x)=x+\mathrm{sfp}(-2x)-\log2$, with $\mathrm{sfp}(x)\defin\log(1+e^x)$ the softplus function,
\begin{align}
  \log f_{\mathrm{vMF}_+}(\bx;\bmu,\kappa)=\log c_{\mathrm{vMF},p}(\kappa)+\kappa\bmu^\top\bx+\|\mathrm{sfp}(-2\kappa\bmu\odot\bx)\|_1,\label{eq:logdens}
\end{align}
with $\mathrm{sfp}$ applied componentwise. This expression is $\log f_{\mathrm{vMF}}(\bx;\bmu,\kappa)$ plus a correction term that is a conditional orthant probability:
\begin{align}
  \Prob{\bZ\in\Spp\mid\bX=\bx}=\Prob{\bS=\bone_p\mid\bX=\bx}=\frac{f_{\mathrm{vMF}}(\bx;\bmu,\kappa)}{f_{\mathrm{vMF}_+}(\bx;\bmu,\kappa)}.\label{eq:signprob}
\end{align}
Folding thus renormalizes the $\mathrm{vMF}$ density pointwise with an explicit probability. The correction $\mathrm{sfp}(-2\kappa\mu_jx_j)=-\log\Prob{S_j=1\mid\bX=\bx}$ vanishes as $\kappa\mu_jx_j\to\infty$ (the sign is almost surely positive, so $f_{\mathrm{vMF}_+}(\bx;\bmu,\kappa)\approx f_{\mathrm{vMF}}(\bx;\bmu,\kappa)$ for large $\kappa$ and $\bmu,\bx\in\Spps$), equals $\log2$ whenever $\mu_jx_j=0$ (the sign is a fair coin, so the correction persists for either $\bmu$ or $\bx$ on $\partial\Spp$), and is largest near uniformity (every sign is a fair coin and the correction is nearly constant in $\bx$). The variation of $\bx\mapsto\|\mathrm{sfp}(-2\kappa\bmu\odot\bx)\|_1$ displaces the mode and reshapes level sets relative to the $\mathrm{vMF}$ law, and is largest for moderate $\kappa$ or for $\bmu$ near $\partial\Spp$.

Nonnegative directional data, such as the $L^2$-normalized term vectors of document collections \citep{Banerjee2005}, are naturally supported on $\Spp$, yet distributions on the orthant are awkward to construct. Restricting a $\mathrm{vMF}$ law to $\Spp$, by conditioning on $\bZ\geq\zero$ or by truncation, divides the density by the orthant probability $\Prob{\bZ\in\Spp}$, which has no closed form, whereas folding divides it by the conditional probability \eqref{eq:signprob}, which does. The orthant $\Spp$ also accommodates compositional data, as the square root $\bx=\sqrt{\by}$ bijectively maps the simplex onto $\Spp$ \citep[e.g.,][]{Scealy2011}; this transformation carries a law on $\Spp$ to one on the simplex, and is an alternative to the traditional logratio transformations \citep[Section~6.2]{aitchison1986compositional}. This connection is exploited by the polynomially tilted pairwise interaction (PPI) model \citep{Scealy2023}, which multiplies a Dirichlet density by the exponential of a quadratic polynomial, but whose generally intractable normalizing constant makes maximum likelihood challenging; its parameters are instead estimated by score matching. The compositional exponential family of \citet[Eq.~(20)]{Li2023a}, the exponential of a homogeneous polynomial in $\bx^{\odot2}$, shares this intractability. Folding avoids these difficulties: \eqref{eq:absvmf2} is a proper density on $\Spp$ with the closed-form constant $2^pc_{\mathrm{vMF},p}(\kappa)$, it is sampled exactly by folding a $\mathrm{vMF}$ draw with the absolute value, and it admits tractable maximum-likelihood inference.

For compositional data, \citet[p.~352]{Scealy2011} proposed the folded Kent distribution, the law of the componentwise absolute value of a Kent-distributed vector, but did not pursue it due to its complexity; \citet[Section~4]{Scealy2014a} later fitted it by an approximate EM algorithm that treats the signs as missing data. Since the $\mathrm{vMF}$ distribution is the Kent distribution with zero ellipticity, $\mathrm{vMF}_+$ is a special case of the folded Kent distribution, for which the $2^p$-term sum collapses. The $\mathrm{vMF}_+$ model as such and its cosh-product representation \eqref{eq:absvmf2} can be traced to the MSc thesis of \citet[Eq.~(2.4)]{harris2024positive}, and the sum form \eqref{eq:absvmfsum} also to \citet[Eq.~(8)]{figueiredo2025folded}, the first as exploratory work, the second as a device for classification. The sum form is also, with a $\mathrm{vMF}$ kernel, the kernel of the compositional density estimators of \citet[Eq.~(8)]{Li2023a} and \citet[Theorem~4]{Yoon2025}, which spread the data over the $2^p$ orthants of $\Sp$ by sign flips and fold a spherical kernel density estimator back onto $\Spp$.

This paper studies $\mathrm{vMF}_+$ as a statistical model in its own right and makes four contributions. First, we develop the likelihood theory: identifiability, score and nonorthogonal Fisher information, and consistency and asymptotic normality of the maximum-likelihood estimator. Second, we derive distributional properties: closed-form marginal densities and moments, with a mean that is typically not collinear with $\bmu$; a characterization of the mode, which may lie on $\partial\Spp$ and be different from $\bmu$; highest-density regions, which are generally not caps; and computationally convenient forms, for arbitrary dimensions, of the $L^2$ distance and the Kullback--Leibler divergence between $\mathrm{vMF}_+$ laws. Third, we transfer the model to the simplex through a square-root map, giving a tractable compositional law and an associated score test of uniformity on $\Spp$. Fourth, we quantify the gains from accounting for the orthant support: a $\mathrm{vMF}$ fit over-concentrates near the faces of $\Spp$ and, on $30$ real datasets, $\mathrm{vMF}_+$ mixtures have a higher or effectively equal log-likelihood than $\mathrm{vMF}$ mixtures with the same number of components, renormalized to $\Spp$ or not, and much smaller prediction regions at equal coverage, especially at high dimensions. The proofs are given in the Supplementary materials.

%-----------------------------------------------%
\section{Likelihood theory}
%-----------------------------------------------%

The density \eqref{eq:absvmfxi} extended to $\bxi\in\R^p$ depends on $\bxi$ only through $|\bxi|$, so it is invariant under the sign changes $\bxi\mapsto\be\odot\bxi$, $\be\in\{-1,1\}^p$. Restricting to $\bxi\in\Rpp$, equivalently to $\bmu\in\Spp$ when $\bxi\neq\zero$, removes this redundancy. With this convention, folding leaves the model identifiable.

\begin{proposition}\label{prp:identif}
Let $p\geq2$. The map $\bxi\in\Rpp\mapsto f_{\mathrm{vMF}_+}(\cdot;\bxi)$ in \eqref{eq:absvmfxi} is injective. In particular, so is $(\bmu,\kappa)\in\Spp\times\R_{++}\mapsto f_{\mathrm{vMF}_+}(\cdot;\bmu,\kappa)$.
\end{proposition}

%-----------------------------------------------%
\subsection{Estimation}
%-----------------------------------------------%

Let $\bX_1,\ldots,\bX_n$ be an i.i.d.\ $\mathrm{vMF}_+(\bmu,\kappa)$ sample. The log-likelihood of $(\bmu,\kappa)$ is
\begin{align*}
  \ell_{\mathrm{vMF}_+}(\bmu,\kappa)=&\;n\log c_{\mathrm{vMF},p}(\kappa)+n\kappa\bmu^\top\bar{\bX}+\sum_{i=1}^n\|\mathrm{sfp}(-2\kappa\bmu\odot\bX_i)\|_1\\
  =&\;\ell_{\mathrm{vMF}}(\bmu,\kappa)+\sum_{i=1}^n\|\mathrm{sfp}(-2\kappa\bmu\odot\bX_i)\|_1,
\end{align*}
where $\ell_{\mathrm{vMF}}(\bmu,\kappa)$ is the $\mathrm{vMF}(\bmu,\kappa)$ log-likelihood. Because of the additional correction term, the $\mathrm{vMF}_+(\bmu,\kappa)$ is not an exponential family and does not admit a simple sufficient statistic.

Likelihood theory begins with the score function, obtained next.

\begin{proposition}\label{prp:lik}
Let $\bxi\in\Rpps$. The score function of $\mathrm{vMF}_+(\bxi)$ for an observation $\bx\in\Spp$ is
\begin{align*}
  \frac{\partial\log f_{\mathrm{vMF}_+}(\bx;\bxi)}{\partial\bxi}=\bx_{\bxi}-A_p(\|\bxi\|)\frac{\bxi}{\|\bxi\|},\quad\bx_{\bxi}\defin\tanh(\bxi\odot\bx)\odot\bx,\quad A_p(\kappa)\defin\frac{I_{p/2}(\kappa)}{I_{p/2-1}(\kappa)}.
\end{align*}
In terms of $(\bmu,\kappa)\in\Spps\times\R_{++}$, with $\bxi=\kappa\bmu/\|\bmu\|$ and $\bN\defin[\kappa(\bI_p-\bmu\bmu^\top),\ \bmu]$, the score is
\begin{align}
  \frac{\partial\log f_{\mathrm{vMF}_+}(\bx;\bmu,\kappa)}{\partial(\bmu^\top,\kappa)^\top}=\bN^\top\{\bx_{\bxi}-A_p(\kappa)\bmu\}=\begin{pmatrix}
    \kappa(\bI_p-\bmu\bmu^\top)\bx_{\bxi}\\
    -A_p(\kappa)+\bmu^\top\bx_{\bxi}
  \end{pmatrix}.\label{eq:scoremukappa}
\end{align}
\end{proposition}

Folding enters the score through $\bx_{\bxi}$, which downweights coordinates with small $\xi_jx_j$ relative to the $\mathrm{vMF}$ score $\partial\log f_{\mathrm{vMF}}(\bz;\bxi)/\partial\bxi=\bz-A_p(\|\bxi\|)\bxi/\|\bxi\|$, $\bz\in\Sp$. From \eqref{eq:signprob}, the signs given the folded observation have the conditional distribution $\Prob{\bS=\bs\mid\bX=\bx}=\prod_{j=1}^p[e^{s_j\xi_jx_j}/\{2\cosh(\xi_jx_j)\}]$, so they are conditionally independent with $\Prob{S_j=1\mid\bX}=(1+e^{-2\xi_jX_j})^{-1}$ and $\mathrm{E}[S_j\mid\bX]=2\Prob{S_j=1\mid\bX}-1=\tanh(\xi_jX_j)$. This gives a deeper look into $\bx_{\bxi}$: since $\bZ=\bS\odot\bX$, then
\begin{align}
  \bX_{\bxi}=\tanh(\bxi\odot\bX)\odot\bX=\mathrm{E}[\bZ\mid\bX].\label{eq:condmean}
\end{align}
Therefore, the score of $\mathrm{vMF}_+$ is the expectation of the $\mathrm{vMF}$ score given the folded observation,
\begin{align*}
  \frac{\partial\log f_{\mathrm{vMF}_+}(\bx;\bxi)}{\partial\bxi}=\mathrm{E}[\bZ\mid\bX=\bx]-\mathrm{E}[\bZ]=\mathrm{E}\bigg[\frac{\partial\log f_{\mathrm{vMF}}(\bZ;\bxi)}{\partial\bxi}\,\bigg|\,\bX=\bx\bigg],
\end{align*}
as for any incomplete-data likelihood \citep[e.g.,][Section~3]{Louis1982}.

The maximum-likelihood estimator $(\hat{\bmu},\hat{\kappa})$ maximizes the log-likelihood numerically on the unconstrained $\bxi$-parametrization, using the score of Proposition~\ref{prp:lik}. The likelihood equations are $\bar{\bX}_{\hat{\bxi}}=A_p(\|\hat{\bxi}\|)\hat{\bxi}/\|\hat{\bxi}\|$, with $\bar{\bX}_{\bxi}\defin n^{-1}\sum_{i=1}^n\tanh(\bxi\odot\bX_i)\odot\bX_i$. The $\mathrm{vMF}$ maximum-likelihood estimators, $\hat{\bmu}_{\mathrm{vMF}}\defin\bar{\bX}/\|\bar{\bX}\|$ and $A_p(\hat{\kappa}_{\mathrm{vMF}})=\|\bar{\bX}\|$, serve as starting values.

A quick alternative to maximum likelihood is to ignore the folding and fit an ordinary $\mathrm{vMF}$ law, given that $\hat{\bmu}_{\mathrm{vMF}}\in\Spp$ for a sample on $\Spp$. Figure~\ref{fig:bias} shows the cost of this shortcut for $p=3,5,10$. Folding inflates $\|\bar{\bX}\|$, so $\hat{\kappa}_{\mathrm{vMF}}$ is over-estimated and targets $\kappa^*>\kappa_0$. For $\bmu_0\in\partial\Spp$ the over-concentration does not vanish as $\kappa_0$ grows, with the ratio $\kappa^*/\kappa_0$ plateauing above one and depending on the number $k$ of zero entries of $\bmu_0$, as given in the next theorem. The ratio increases with $k$: from one for $\bmu_0\in\Spps$ to $1/(1-2/\pi)\approx2.75$ for $\bmu_0=\be_j$. The $\mathrm{vMF}_+$ maximum-likelihood estimator is far less biased and essentially unbiased once $\kappa_0$ is moderate.

\begin{theorem}\label{thm:plateau}
Let $\bX_1,\ldots,\bX_n$ be i.i.d.\ $\mathrm{vMF}_+(\bmu_0,\kappa_0)$, with $\bmu_0\in\Spp$ having $k$ zero entries and $\kappa_0>0$. Then $\hat{\kappa}_{\mathrm{vMF}}\to\kappa^*$ a.s. as $n\to\infty$, where $\kappa^*>\kappa_0$ and, as $\kappa_0\to\infty$ with $\bmu_0$ fixed,
\begin{align}
  \frac{\kappa^*}{\kappa_0}\to\frac{p-1}{p-1-2k/\pi}.\label{eq:plateau}
\end{align}
\end{theorem}

\begin{figure}[!ht]
  \centering
  \includegraphics[width=\textwidth]{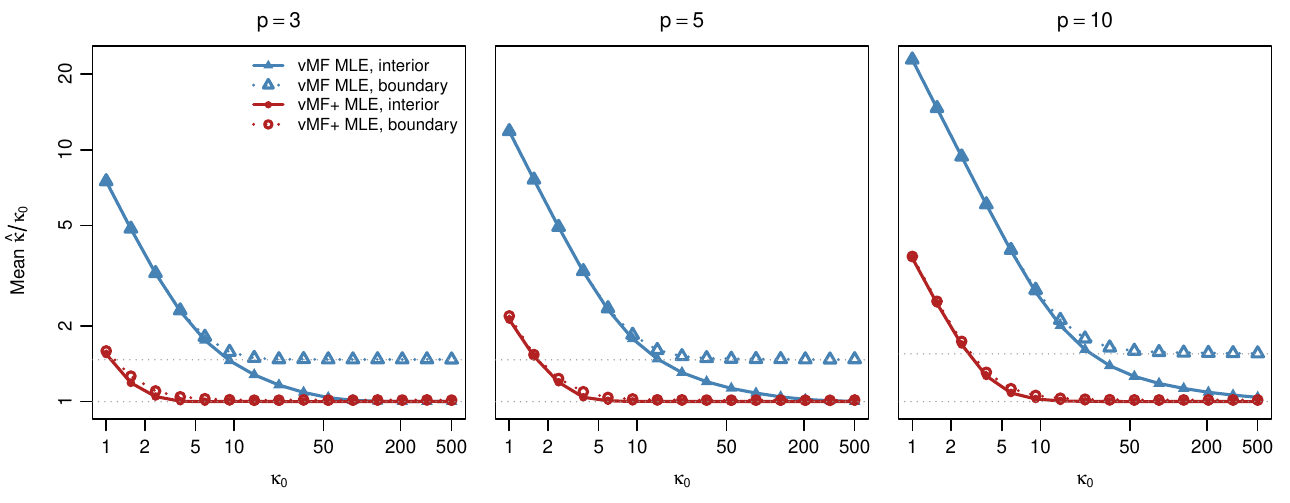}
  \caption{Mean ratio $\hat{\kappa}/\kappa_0$, over $1000$ samples of size $n=1000$ from $\mathrm{vMF}_+(\bmu_0,\kappa_0)$, across dimensions $p=3,5,10$, for the $\mathrm{vMF}$ and $\mathrm{vMF}_+$ maximum-likelihood estimators. The interior and boundary direction parameters are $\bmu_0\propto(1,2,\ldots,p)^\top$ and $\bmu_0\propto(0,\stackrel{\lfloor p/2\rfloor}{\ldots},0,1,\stackrel{\lceil p/2\rceil}{\ldots},1)^\top$, respectively. The gray dotted lines mark the limit \eqref{eq:plateau}, with $k=0$ and $k=\lfloor p/2\rfloor$, respectively one and $1.47$, $1.47$, and $1.55$ for $p=3,5,10$. Both axes are on the log scale.}
  \label{fig:bias}
\end{figure}

Ignoring the folding also decreases the likelihood. Since $0<\mathrm{sfp}(-u)\leq\log2$ for $u\geq0$, with equality only at $u=0$, \eqref{eq:logdens} gives, for $\bmu,\bx\in\Spp$ and $k(\bx)$ the number of zero entries of $\bx$,
\begin{align}
  \log\frac{f_{\mathrm{vMF}_+}(\bx;\bmu,\kappa)}{f_{\mathrm{vMF}}(\bx;\bmu,\kappa)}=\|\mathrm{sfp}(-2\kappa\bmu\odot\bx)\|_1\in\big[k(\bx)\log2,p\log2\big].\label{eq:gofgap}
\end{align}
Therefore, $\ell_{\mathrm{vMF}_+}(\bmu,\kappa)\geq\ell_{\mathrm{vMF}}(\bmu,\kappa)+\log2\sum_{i=1}^nk(\bX_i)$, so the $\mathrm{vMF}_+$- and $\mathrm{vMF}$-maximized likelihoods from the same sample satisfy the inequality $\hat\ell_{\mathrm{vMF}_+}\geq\hat\ell_{\mathrm{vMF}}+\log2\sum_{i=1}^nk(\bX_i)$.

%-----------------------------------------------%
\subsection{Inference}
%-----------------------------------------------%

Taking expectations in \eqref{eq:condmean}, or using that the score has zero mean, gives the moment identity
\begin{align}
  \mathrm{E}[\bX_{\bxi}]=\mathrm{E}[\bZ]=A_p(\kappa)\bmu,\label{eq:meanfold}
\end{align}
so the folded statistic $\bX_{\bxi}$ shares the mean resultant length of the $\mathrm{vMF}$ distribution. The Fisher information is the covariance matrix of $\bX_{\bxi}$. By \eqref{eq:condmean}, it is the covariance of $\bZ$, the $\mathrm{vMF}$ Fisher information for $\bxi$, minus the expected conditional covariance of $\bZ$ given $\bX$.

\begin{proposition}\label{prp:fisher}
Let $\bxi\in\Rpps$, $\bZ\sim\mathrm{vMF}(\bxi)$, and $\bX=|\bZ|$. The Fisher information matrix of $\mathrm{vMF}_+(\bxi)$ is positive definite and equals
\begin{align}
  \bcalI(\bxi)=\mathrm{Var}[\bX_{\bxi}]=\mathrm{Var}[\bZ]-\bD(\bxi),\label{eq:infodecomp}
\end{align}
where $\mathrm{Var}[\bZ]=\{A_p(\kappa)/\kappa\}\bI_p+\{1-pA_p(\kappa)/\kappa-A_p(\kappa)^2\}\bmu\bmu^\top$ and
\begin{align}
  \bD(\bxi)\defin\mathrm{E}\big[\mathrm{Var}[\bZ\mid\bX]\big]=\operatorname{diag}\big(\mathrm{E}[\bX^{\odot2}\odot\operatorname{sech}^2(\bxi\odot\bX)]\big).\label{eq:infoloss}
\end{align}
In terms of $(\bmu,\kappa)\in\Spps\times\R_{++}$, $\bcalI(\bmu,\kappa)=\bN^\top\bcalI(\bxi)\bN$.
\end{proposition}

The off-diagonal entries of $\bcalI(\bxi)$ are those of the $\mathrm{vMF}$ information, and the diagonal ones require only the $p$ univariate integrals $\mathrm{E}[X_j^2\operatorname{sech}^2(\xi_jX_j)]$ against the marginal densities \eqref{eq:margone}. The decomposition \eqref{eq:infodecomp} is the missing-information principle for incomplete data \citep[Eq.~(3.3)]{Louis1982}: $\bD(\bxi)$ is the information on $\bxi$ carried by the signs and lost through folding. Note $\bcalI(\bmu,\kappa)$ is singular and only its tangential reduction in Theorem~\ref{thm:clt} is inverted.

For the $\mathrm{vMF}$ distribution the mean direction and the concentration are orthogonal parameters, and their maximum-likelihood estimators are asymptotically independent \citep[Section~10.3.1]{Mardia1999a}. Folding breaks this orthogonality, except for the symmetric direction.

\begin{corollary}\label{cor:nonorth}
Under the conditions of Proposition~\ref{prp:fisher}, the direction-concentration block of $\bcalI(\bmu,\kappa)$ is $\bcalI_{\bmu\kappa}(\bmu,\kappa)=-\kappa(\bI_p-\bmu\bmu^\top)\bD(\bxi)\bmu$. This block vanishes if and only if the diagonal entries of $\bD(\bxi)$ are equal, which happens for $\bmu=p^{-1/2}\bone_p$ and $\kappa>0$.
\end{corollary}

The positive-definite information and the compactness of $\Spp$ are the ingredients for classical likelihood asymptotics, which we state first for $\bxi$ and then, by the delta method, for $(\bmu,\kappa)$.

\begin{theorem}\label{thm:clt}
Let $\bX_1,\ldots,\bX_n$ be i.i.d.\ $\mathrm{vMF}_+(\bxi_0)$ with $\bxi_0\in\Rpps$, $\kappa_0=\|\bxi_0\|$, and $\bmu_0=\bxi_0/\kappa_0$. Then, with probability tending to one, the likelihood equations admit a solution sequence $\hat{\bxi}_n$ that is consistent and asymptotically normal:
\begin{align*}
  \sqrt{n}(\hat{\bxi}_n-\bxi_0)\xrightarrow{d}\mathcal{N}_p\{\zero,\bcalI(\bxi_0)^{-1}\}.
\end{align*}
Consequently, for $(\hat{\bmu}_n,\hat{\kappa}_n)\defin(\hat{\bxi}_n/\|\hat{\bxi}_n\|,\|\hat{\bxi}_n\|)$ and a $p\times(p-1)$ matrix $\bB_{\bmu_0}$ whose columns form an orthonormal complement of $\bmu_0$,
\begin{align*}
  \sqrt{n}\begin{pmatrix}
    \bB_{\bmu_0}^\top(\hat{\bmu}_n-\bmu_0)\\[0.3ex]
    \hat{\kappa}_n-\kappa_0
  \end{pmatrix}\xrightarrow{d}\mathcal{N}_p(\zero,\bcalI_{\bmu_0}^{-1}),\qquad\bcalI_{\bmu_0}=\bM^\top\bcalI(\bxi_0)\bM,\qquad\bM\defin[\kappa_0\bB_{\bmu_0},\ \bmu_0].
\end{align*}
\end{theorem}

\begin{remark}\label{rmk:boundary}
Theorem~\ref{thm:clt} requires $\bxi_0\in\Rpps$. If $\xi_{0j}=0$ for some $j$, the score in $\xi_j$ vanishes and $\bcalI(\bxi_0)$ is singular, which violates the regularity conditions of \citet{Self1987} for parameters on the boundary. As later considered in Section~\ref{subsec:dirichlet}, the reparametrization of \eqref{eq:absvmfxi} in terms of $\bnu\defin\bxi^{\odot2}\in\Rpp$ (by evenness in $\bxi$ of \eqref{eq:absvmfxi}) yields a positive-definite $\bcalI(\bnu_0)$ when $\nu_{0j}=0$ for some, but not all, $j$. This boundary case corresponds to \citet[Case~3]{Self1987}, with their Theorem~2 giving, for $\hat{\bnu}_n\defin\hat{\bxi}_n^{\odot2}$, the limit of $\sqrt{n}(\hat{\bnu}_n-\bnu_0)$ as the projection $\arg\min_{\btheta\in C}(\bW-\btheta)^\top\bcalI(\bnu_0)(\bW-\btheta)$ of $\bW\sim\mathcal{N}_p\{\zero,\bcalI(\bnu_0)^{-1}\}$ onto the cone $C=\{\btheta\in\R^p:\theta_j\geq0\text{ if }\nu_{0j}=0\}$. Hence, the coordinates of $\hat{\bxi}_n$ for nonzero entries of $\bxi_0$ remain $n^{1/2}$-consistent, whereas those for zero entries are only $n^{1/4}$-consistent. The fully degenerate case $\bxi_0=\zero$ is studied as a testing problem in Section~\ref{subsec:dirichlet}.
\end{remark}

%-----------------------------------------------%
\section{Properties}
%-----------------------------------------------%

%-----------------------------------------------%
\subsection{Marginal densities}
%-----------------------------------------------%

The one- and two-dimensional marginals of $\mathrm{vMF}_+(\bmu,\kappa)$ have closed forms in terms of normalizing constants, driving the moment computations below and the evaluation of $\bcalI(\bxi)$ above.

\begin{proposition}\label{prp:marg}
Let $\bX\sim\mathrm{vMF}_+(\bmu,\kappa)$ with $\bmu\in\Spp$ and $\kappa\geq0$. Let $s,t\in[0,1]$. For $p\geq2$, $X_j$ has density
\begin{align}
  f_{X_j}(t)=\frac{2c_{\mathrm{vMF},p}(\kappa)\cosh(\kappa\mu_jt)(1-t^2)^{(p-3)/2}}{c_{\mathrm{vMF},p-1}\big(\kappa\{(1-\mu_j^2)(1-t^2)\}^{1/2}\big)}.\label{eq:margone}
\end{align}
For $p\geq3$ and $j\neq k$, $(X_j,X_k)$ has density
\begin{align}
  f_{X_j,X_k}(s,t)=\frac{4c_{\mathrm{vMF},p}(\kappa)\cosh(\kappa\mu_js)\cosh(\kappa\mu_kt)(1-s^2-t^2)^{(p-4)/2}}{c_{\mathrm{vMF},p-2}\big(\kappa\{(1-\mu_j^2-\mu_k^2)(1-s^2-t^2)\}^{1/2}\big)},\quad s^2+t^2\leq1.\label{eq:margtwo}
\end{align}
\end{proposition}

%-----------------------------------------------%
\subsection{Moments}
%-----------------------------------------------%

Unlike the $\mathrm{vMF}$ distribution, whose mean is collinear with $\bmu$, that of $\mathrm{vMF}_+$ need not be, as hinted by \eqref{eq:meanfold}. The exception is when $\bmu=p^{-1/2}\bone_p$.

\begin{corollary}\label{cor:mom}
Let $\bX\sim\mathrm{vMF}_+(\bmu,\kappa)$ with $\bmu\in\Spp$ and $\kappa\geq0$. Then, for $j=1,\ldots,p$,
\begin{align}
  \mathrm{E}[X_j]=2c_{\mathrm{vMF},p}(\kappa)\int_0^1\frac{t\cosh(\kappa\mu_jt)(1-t^2)^{(p-3)/2}}{c_{\mathrm{vMF},p-1}\big(\kappa\{(1-\mu_j^2)(1-t^2)\}^{1/2}\big)}\,\rd t.\label{eq:mean}
\end{align}
For $\mu_j=0$ and $\kappa>0$,
$\mathrm{E}[X_j]=\{2/(\pi\kappa)\}^{1/2}I_{(p-1)/2}(\kappa)/I_{p/2-1}(\kappa)$; for $\kappa=0$, $\mathrm{E}[X_j]=\Gamma(p/2)/[\sqrt{\pi}\,\Gamma\{(p+1)/2\}]$.
\end{corollary}

For the $\mathrm{vMF}$ distribution, $\sinh$ appears in place of $\cosh$ in \eqref{eq:mean}, the integral simplifying to $A_p(\kappa)\mu_j$. However, \eqref{eq:mean} does not admit that simplification.

\begin{proposition}\label{prp:secondmom}
Let $\bX\sim\mathrm{vMF}_+(\bmu,\kappa)$ with $\bmu\in\Spp$ and $\kappa\geq0$, and let $A_p(\kappa)$ as in Proposition~\ref{prp:lik}.~Define
\begin{align*}
  \lambda_\kappa\defin\frac{pA_p(\kappa)}{\kappa},\qquad\gamma_\kappa\defin\frac{p(p+2)(1-\lambda_\kappa)}{\kappa^2},\qquad\eta_\kappa\defin1-\lambda_\kappa-\frac{(p+4)(\lambda_\kappa-\gamma_\kappa)}{p},
\end{align*}
with $\lambda_0=\gamma_0=1$ and $\eta_0=0$ by continuity. For $\kappa>0$, $0<\gamma_\kappa<\lambda_\kappa<1$ and $0<\eta_\kappa<1$, and $(\lambda_\kappa,\gamma_\kappa,\eta_\kappa)\to(0,0,1)$ as $\kappa\to\infty$.

The even moments up to fourth order are, for $j,k=1,\ldots,p$ with $j\neq k$,
\begin{align*}
  \mathrm{E}[X_j^2]=&\;\lambda_\kappa\frac{1}{p}+(1-\lambda_\kappa)\mu_j^2,\\
  \mathrm{E}[X_j^4]=&\;\gamma_\kappa\frac{3}{p(p+2)}+(\lambda_\kappa-\gamma_\kappa)\frac{6\mu_j^2}{p}+\eta_\kappa\mu_j^4,\\
  \mathrm{E}[X_j^2X_k^2]=&\;\gamma_\kappa\frac{1}{p(p+2)}+(\lambda_\kappa-\gamma_\kappa)\frac{\mu_j^2+\mu_k^2}{p}+\eta_\kappa\mu_j^2\mu_k^2.
\end{align*}
For $p\geq3$, the off-diagonal moments are, for $j\neq k$,
\begin{align*}
  \mathrm{E}[X_jX_k]=4c_{\mathrm{vMF},p}(\kappa)\int_0^1\!\!\int_0^{\sqrt{1-s^2}}\frac{st\cosh(\kappa\mu_js)\cosh(\kappa\mu_kt)(1-s^2-t^2)^{(p-4)/2}}{c_{\mathrm{vMF},p-2}\big(\kappa\big\{(1-\mu_j^2-\mu_k^2)(1-s^2-t^2)\big\}^{1/2}\big)}\,\rd t\,\rd s.
\end{align*}
\end{proposition}

\begin{remark}\label{rmk:secondmom}
Each even moment combines its value under uniformity on $\Spp$ ($\kappa=0$), with its value under the point mass at $\bmu$ ($\kappa\to\infty$). The second moment is a convex mixture of both cases, while the fourth moments additionally carry a cross term. In particular, $\mathrm{E}[\bX^{\odot2}]=p^{-1}\bone_p$ for every $\kappa\geq0$ when $\bmu=p^{-1/2}\bone_p$.
\end{remark}

%-----------------------------------------------%
\subsection{Mode}
%-----------------------------------------------%

Folding generally displaces the mode of $\mathrm{vMF}_+(\bxi)$ from the direction parameter $\bmu=\bxi/\|\bxi\|$, most visibly near the boundary of $\Spp$ (see Fig.~\ref{fig:modes}). Only the term
\begin{align}
  g(\bx)\defin\sum_{j=1}^p\log\cosh(\xi_jx_j),\qquad\nabla g(\bx)=\tanh(\bxi\odot\bx)\odot\bxi\geq\zero,\label{eq:g}
\end{align}
of $\log f_{\mathrm{vMF}_+}(\bx;\bxi)$ depends on $\bx$, so the mode maximizes $g$ over $\Spp$. As a function of $\by=\bx^{\odot2}$, ranging over the convex set $\{\by\in\Rpp:\|\by\|_1=1\}$, $g$ is a sum of the concave functions $\log\cosh(\xi_j\sqrt{y_j})$, so every local maximum of $g$ over $\Spp$ is global. The next result shows that it is unique and computes it by root finding.

\begin{proposition}\label{prp:mode}
Let $\bxi\in\Rpp\setminus\{\zero\}$, $\xi_{\max}\defin\max_j\xi_j$, and, for $\lambda>0$, let $r_j(\lambda)$ be the largest root $r\geq0$ of $\xi_j\tanh(\xi_jr)=\lambda r$. Then:
\begin{enumerate}[label=\textit{(\roman*)},ref=\textit{(\roman*)}]
  \item\label{it:modeunique} the mode $\bmm$ of $\mathrm{vMF}_+(\bxi)$ is the unique maximizer of $g$ over $\Spp$;
  \item\label{it:modecomp} $\bmm=(r_1(\lambda_{\bmm}),\ldots,r_p(\lambda_{\bmm}))^\top$, where $\lambda_{\bmm}\defin\|\nabla g(\bmm)\|\in[\xi_{\max}\tanh\xi_{\max},\xi_{\max}^2)$ is the unique root of $\sum_{j=1}^pr_j(\lambda)^2=1$;
  \item\label{it:modeactive} $m_j>0$ if and only if $\xi_j^2>\lambda_{\bmm}$.
\end{enumerate}
\end{proposition}

To compute $\bmm$, $\sum_{j=1}^pr_j(\lambda)^2=1$ is solved for $\lambda$ on $[\xi_{\max}\tanh\xi_{\max},\xi_{\max}^2]$, which gives $\lambda_{\bmm}$ and then $m_j=r_j(\lambda_{\bmm})$. Each evaluation of this equation on $\lambda$ requires the $p$ scalar roots $r_j(\lambda)$, which are $0$ if $\xi_j^2\leq\lambda$ and otherwise solve $\xi_j\tanh(\xi_jr)=\lambda r$ in $(0,1]$, as $\lambda\geq\xi_j\tanh\xi_j$.

\begin{figure}[!ht]
  \centering
  \includegraphics[width=\linewidth]{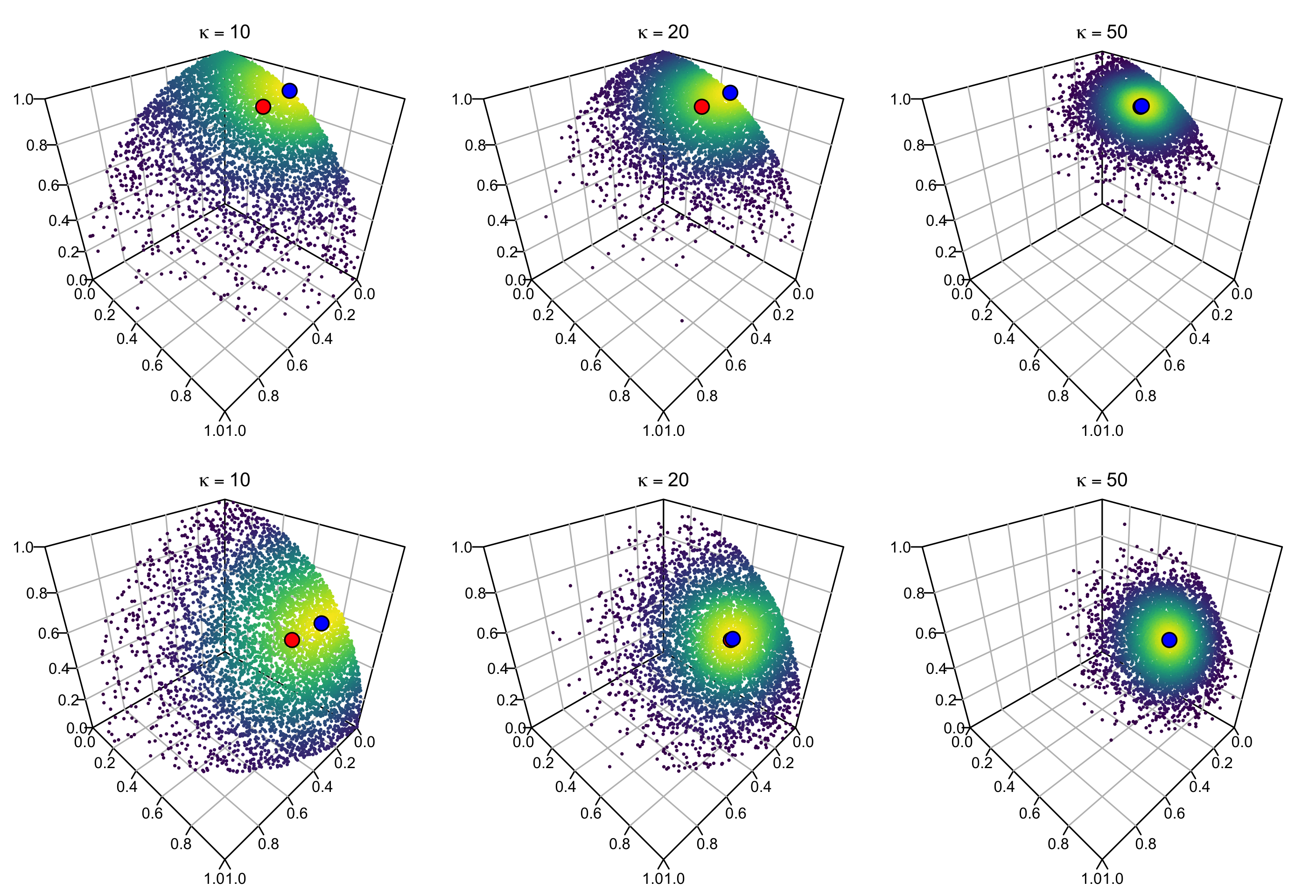}
  \caption{Samples from $\mathrm{vMF}_+(\bmu,\kappa)$ on $\mathbb{S}^2_+$, along with the direction parameter $\bmu$ (red) and the mode $\bmm$ (blue). A sample of size $n=5000$ is colored according to the within-panel density rank. Columns are $\kappa=10,20,50$ (left to right); rows correspond to the direction parameters $\bmu\approx(0.200,0.450,0.870)^\top$ (top) and $\bmu\approx(0.320,0.741,0.591)^\top$ (bottom). The mode $\bmm$ approaches $\bmu$ as $\kappa$ grows, sitting on $\partial\mathbb{S}^2_+$ away from $\bmu$ for moderate $\kappa$ and $\bmu$ close to $\partial\mathbb{S}^2_+$ (top row).}
  \label{fig:modes}
\end{figure}

\begin{remark}
Proposition~\ref{prp:mode}\ref{it:modeactive} implies the mode keeps the coordinates with the largest $\xi_j$ and folds the weakly aligned ones onto $\partial\Spp$. For $\bmu\in\Spps$, boundary modes are associated with small-to-moderate concentrations: as $\kappa=\|\bxi\|\to\infty$, eventually $\xi_j^2>\lambda_{\bmm}$ for all $j$, since $\lambda_{\bmm}\leq\kappa$ while $\xi_j^2=\kappa^2\mu_j^2$, and $\bmm\to\bmu$; as $\kappa\to0$, $\bmm$ collapses onto $\be_{j^*}$ with $j^*=\arg\max_j\mu_j$, when unique, since $\lambda_{\bmm}\geq\xi_{j^*}\tanh\xi_{j^*}=\kappa^2\mu_{j^*}^2\{1+O(\kappa^2)\}$ exceeds every other $\xi_j^2$. If instead $\mu_j=0$, then $\xi_j^2=0<\lambda_{\bmm}$ and $m_j=0$ for every $\kappa>0$.
\end{remark}

In the top row of Fig.~\ref{fig:modes}, the condition in Proposition~\ref{prp:mode}\ref{it:modeactive} folds the smallest coordinate for $\kappa=10$ and $20$ ($\xi_1^2=4.0\leq\lambda_{\bmm}=9.7$ for $\kappa=10$) and activates it by $\kappa=50$ ($\xi_1^2=100.1>\lambda_{\bmm}=49.9$), when the mode merges with $\bmu$. In the bottom row, all coordinates are active, the smallest only narrowly for $\kappa=10$ ($\xi_1^2=10.3>\lambda_{\bmm}=9.6$), where $\bmm$ is visibly displaced from~$\bmu$.

%-----------------------------------------------%
\subsection{Highest density regions}
\label{subsec:hdrs}
%-----------------------------------------------%

A highest-density region \citep{Hyndman1996} for $\bX\sim f$ is the (super-)level set $\{f(\bx)\geq c_\alpha\}$, with $c_\alpha$ fixed by $\Prob{f(\bX)\geq c_\alpha}=1-\alpha$. A highest-density region is thus the smallest set containing $\bX$ with $1-\alpha$ probability. The $\mathrm{vMF}$ highest-density regions are spherical caps about $\bmu$. However, the $\mathrm{vMF}_+$ regions admit no such reduction in general and, since $f_{\mathrm{vMF}_+}(\bx;\bxi)\propto e^{g(\bx)}$, they are level sets of $g$~in~\eqref{eq:g}.

\begin{proposition}\label{prp:hdrs}
Let $\bxi\in\Rpp\setminus\{\zero\}$ and $\alpha\in(0,1)$. Let $\bX\sim\mathrm{vMF}_+(\bxi)$ and $\bZ\sim\mathrm{vMF}(\bxi)$. The highest-density region of $\bX$ with probability content $1-\alpha$ is
\begin{align}
  R_\alpha\defin\{\bx\in\Spp:g(\bx)\geq s_\alpha\},\label{eq:region}
\end{align}
where $s_\alpha$ is the $\alpha$-quantile of $g(\bX)$. Moreover:
\begin{enumerate}[label=\textit{(\roman*)},ref=\textit{(\roman*)}]
  \item\label{it:levelquant} $s_\alpha$ is also the $\alpha$-quantile of $g(\bZ)$;
  \item\label{it:levelcapiff} for $p\geq3$, $R_\alpha$ is a cap about $\bmu$ for every $\alpha\in(0,1)$ if and only if $\bmu=\be_j$ for some $j$;
  \item\label{it:levelcap} the highest-density region of $\bZ$ is the cap $C_\alpha\defin\{\bz\in\Sp:\bmu^\top\bz\geq t_\alpha\}$, where $t_\alpha$ is the $\alpha$-quantile of $\bmu^\top\bZ$, a random variable with density proportional to $t\mapsto(1-t^2)^{(p-3)/2}e^{\kappa t}$.
\end{enumerate}
\end{proposition}

In practice $s_\alpha$ is estimated by the empirical $\alpha$-quantile of the sample $\{g(\bX_1),\ldots,\allowbreak g(\bX_n)\}$.

The cap of Proposition~\ref{prp:hdrs}\ref{it:levelcap} is the na\"ive $\mathrm{vMF}$ region and spreads outside of $\Spp$. Recalibrating it to hold probability $1-\alpha$ on $\Spp$ yields $C^+_\alpha\defin\{\bx\in\Spp:\bmu^\top\bx\geq t^+_\alpha\}$, with $t^+_\alpha$ the $\alpha$-quantile of $\bmu^\top\bZ$ conditional on $\bZ\in\Spp$. For low $p$, $t^+_\alpha$ can be approximated by simulating $(\bZ\mid \bZ\in\Spp)$ by rejection sampling; for moderate or large $p$, since $\Prob{\bZ\in\Spp}$ decreases exponentially with $p$, an importance sampling approach is needed, as used in Section~\ref{subsec:mixtures}.

Figure~\ref{fig:regionshape} contrasts the region $R_\alpha$ with the two $\mathrm{vMF}$ caps for $\alpha=0.50$. The na\"ive cap $C_\alpha$ is larger than needed, over-covering under the $\mathrm{vMF}_+$ model (from left to right, the probability contents are $0.61$, $0.72$, and $0.98$). The renormalized cap $C^+_\alpha$ ignores the boundary of $\Spp$, resulting in either over-covering (left and center, with $11\pct$ larger areas) or under-covering (right).

\begin{figure}[!ht]
  \centering
  \includegraphics[width=\linewidth]{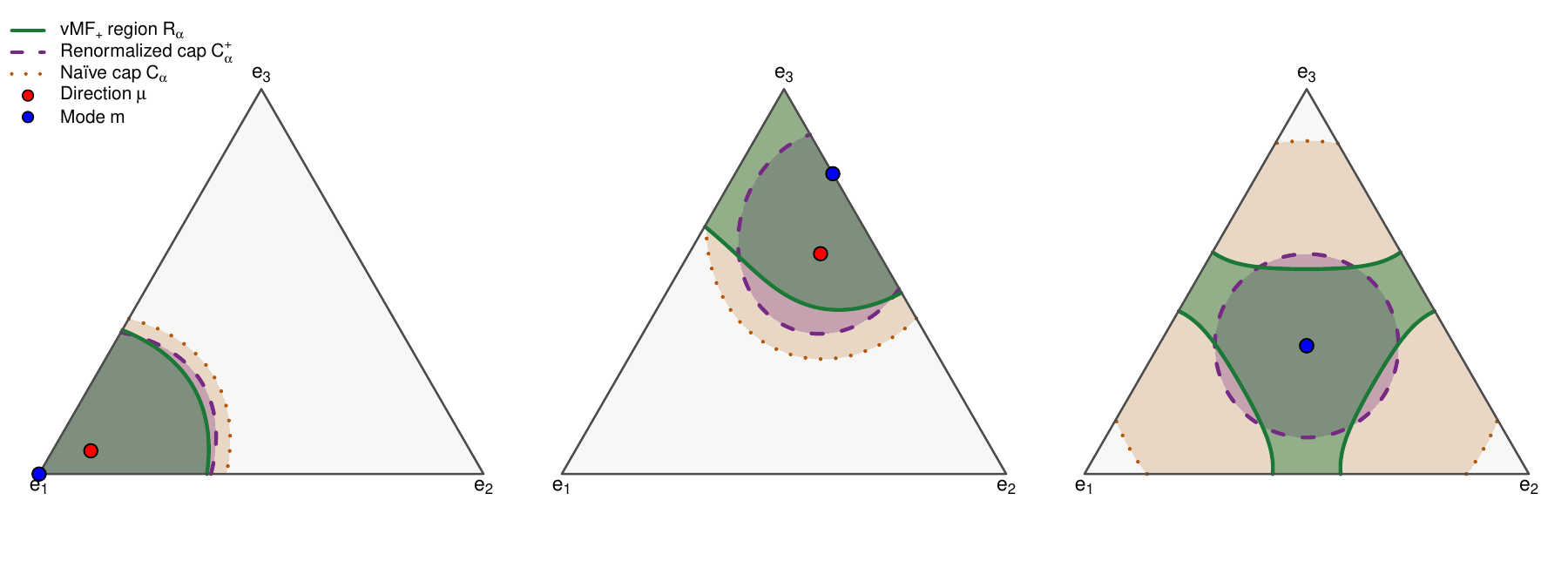}
  \caption{Region $R_\alpha$ of the $\mathrm{vMF}_+(\bmu,\kappa)$ (green), compared with the na\"ive cap $C_\alpha$ (orange dotted) and the renormalized cap $C^+_\alpha$ (purple dashed) of the $\mathrm{vMF}(\bmu,\kappa)$. All regions/caps have probability $1-\alpha=0.50$ under their respective laws. A central projection of $\mathbb{S}^2_+$ onto the simplex is used, showing the direction parameter $\bmu$ (red) and mode $\bmm$ (blue) of the $\mathrm{vMF}_+$. \emph{Left} ($\bmu\approx(0.992,0.100,0.070)^\top$, $\kappa=5$): $\bmm=\be_1$, $R_\alpha$ is a slight distortion of $C^+_\alpha$, equal to it only at a vertex. \emph{Center} ($\bmu\approx(0.200,0.450,0.870)^\top$, $\kappa=5$): $\bmm\approx(0,0.271,0.963)^\top$, $R_\alpha$ extends to the face $\{x_1=0\}$ containing $\bmm$, while $C^+_\alpha$ stays round about $\bmu$, missing the mass near the face and spreading into the lower-density interior. \emph{Right} ($\bmu=(1,1,1)^\top/\sqrt{3}$, $\kappa=2$): $\bmm=\bmu$, the folded mass accumulates along the boundary faces, so $R_\alpha$ reaches them and excludes only the vertex corners, whereas $C^+_\alpha$ is a central disc and the na\"ive cap swells to nearly the whole orthant.}
  \label{fig:regionshape}
\end{figure}

\begin{remark}\label{rmk:regionlimit}
For fixed $\bmu\in\Spps$ and $\kappa\to\infty$, $g(\bx)=\bxi^\top\bx-p\log2+o(1)$ by $\log\cosh u=u-\log2+o(1)$, so $R_\alpha$ tends to the cap $\{\bmu^\top\bx\geq(s_\alpha+p\log2)/\kappa\}$, whose threshold differs from $t_\alpha$ and $t^+_\alpha$ by $o(1/\kappa)$, as follows from Proposition~\ref{prp:hdrs}\ref{it:levelquant} and $\Prob{\bZ\in\Spp}\to1$. Hence $R_\alpha$, $C_\alpha\cap\Spp$, and $C^+_\alpha$ coincide asymptotically as $\kappa\to\infty$. If the face has $k$ exact zeros, each contributes $\log\cosh0=0$ instead of $-\log2$, lowering the threshold by $k\log2/\kappa$.
\end{remark}

%-----------------------------------------------%
\subsection{\texorpdfstring{$L^2$}{L2} distance and Kullback--Leibler divergence}
%-----------------------------------------------%

The two expressions of the $\mathrm{vMF}_+$ density, \eqref{eq:absvmfsum} and \eqref{eq:absvmf2}, carry over to the inner product $\langle f_1,f_2\rangle\defin\int_{\Spp}f_1(\bx)f_2(\bx)\,\spm(\rd\bx)$ on $L^2(\Spp)$ between two $\mathrm{vMF}_+$ densities, and both can be exploited with different advantages. The sum form involves only normalizing constants, but scales poorly with $p$. The product form needs a single univariate integral, and scales linearly with $p$. Either form gives $\|f_1-f_2\|_2^2=\langle f_1,f_1\rangle+\langle f_2,f_2\rangle-2\langle f_1,f_2\rangle$. By bilinearity, the identities extend to $L^2$ distances between mixtures of $\mathrm{vMF}_+$ densities.

\begin{proposition}\label{prp:inner}
Let $f_i\defin f_{\mathrm{vMF}_+}(\cdot;\bmu_i,\kappa_i)$ and $\bxi_i\defin\kappa_i\bmu_i\in\Rpp$, $i=1,2$. Then,
\begin{align}
  \langle f_1,f_2\rangle=c_{\mathrm{vMF},p}(\kappa_1)c_{\mathrm{vMF},p}(\kappa_2)\sum_{\be\in\{-1,1\}^p}\big\{c_{\mathrm{vMF},p}\big(\|\bxi_1+\be\odot\bxi_2\|\big)\big\}^{-1}.\label{eq:innersum}
\end{align}
Alternatively, for every $\tau>0$,
\begin{align}
  \langle f_1,f_2\rangle=2^{p+2}\pi^{p/2-1}\tau^{1-p/2}c_{\mathrm{vMF},p}(\kappa_1)c_{\mathrm{vMF},p}(\kappa_2)\int_0^\infty\mathrm{Re}\big\{w^{1-p}G(\tau w^2)\big\}\,\rd u,\label{eq:innerint}
\end{align}
where $w\defin1+\mathrm{i}u$ and $G(t)\defin\exp\{t+(\kappa_1^2+\kappa_2^2)/(4t)\}\prod_{j=1}^p\cosh\{\xi_{1j}\xi_{2j}/(2t)\}$. Moreover, $|w^{1-p}G(\tau w^2)|\leq e^{-\tau u^2}G(\tau)$ for every $u\geq0$.
\end{proposition}

Computation of \eqref{eq:innersum} is elementary for $p=3$, where $c_{\mathrm{vMF},3}(\kappa)=\kappa/(4\pi\sinh\kappa)$ and, writing $R_{\be}=\|\bxi_1+\be\odot\bxi_2\|$, $\langle f_1,f_2\rangle=\kappa_1\kappa_2(4\pi\sinh\kappa_1\,\sinh\kappa_2)^{-1}\sum_{\be\in\{-1,1\}^3}\sinh(R_{\be})/R_{\be}$, with $\sinh(R_{\be})/R_{\be}$ and $\kappa_i/\sinh\kappa_i$ understood as $1$ at zero, by continuity.

Expression \eqref{eq:innerint} is computationally practical for large $p$: its integrand costs $O(p)$ and, by the bound in Proposition~\ref{prp:inner}, its tail is not heavier than that of a Gaussian. However, the integrand is not positive, so a poor $\tau$ can inflate the peak $G(\tau)$ and make the integral evaluation numerically unstable due to cancellation. We consider the minimizer $\tau^*$ of the bound $\tau^{1-p/2}\int_0^\infty e^{-\tau u^2}G(\tau)\,\rd u=(\pi/4)^{1/2}\tau^{(1-p)/2}G(\tau)$, obtained from the integrand bound. Bounding $\cosh\{\xi_{1j}\xi_{2j}/(2\tau)\}\leq\exp\{\xi_{1j}\xi_{2j}/(2\tau)\}$ in $G(\tau)$ gives $\exp\{\tau+\|\bxi_1+\bxi_2\|^2/(4\tau)\}$, since $\kappa_1^2+\kappa_2^2+2\bxi_1^\top\bxi_2=\|\bxi_1+\bxi_2\|^2$. The minimizer of $\tau^{(1-p)/2}$ times this bound solves $4\tau^2-2(p-1)\tau-\|\bxi_1+\bxi_2\|^2=0$, which gives the explicit approximation $\tau^*\approx[p-1+\{(p-1)^2+4\|\bxi_1+\bxi_2\|^2\}^{1/2}]/4$.

The Kullback--Leibler divergence $\mathrm{KL}(f_1\,\|\,f_2)\defin\int_{\Spp}\log\{f_1(\bx)/f_2(\bx)\}f_1(\bx)\,\spm(\rd\bx)$ is less explicit than the $L^2$ distance, but \eqref{eq:logdens} allows notably simplifying it to $p$ univariate integrals.

\begin{proposition}\label{prp:kl}
Let the context of Proposition~\ref{prp:inner} and $\bX_1=(X_{11},\ldots,X_{1p})\sim f_1$. Then,
\begin{align}
  \mathrm{KL}(f_1\,\|\,f_2)=&\;\log\frac{c_{\mathrm{vMF},p}(\kappa_1)}{c_{\mathrm{vMF},p}(\kappa_2)}+(\bxi_1-\bxi_2)^\top\mathrm{E}[\bX_1]\nonumber\\
  &+\sum_{j=1}^p\mathrm{E}\big[\mathrm{sfp}(-2\xi_{1j}X_{1j})-\mathrm{sfp}(-2\xi_{2j}X_{1j})\big],\label{eq:kl}
\end{align}
where the entries of $\mathrm{E}[\bX_1]$ are given by \eqref{eq:mean} and the remaining expectations are univariate integrals with respect to the marginal densities \eqref{eq:margone}.
\end{proposition}

The first two terms of \eqref{eq:kl} are the divergence between $\mathrm{vMF}(\bmu_1,\kappa_1)$ and $\mathrm{vMF}(\bmu_2,\kappa_2)$ with $\mathrm{E}[\bX_1]$ instead of the $\mathrm{vMF}$ expectation $A_p(\kappa_1)\bmu_1$. The third is the expected difference of the softplus corrections in \eqref{eq:logdens}, and vanishes as $\kappa_1,\kappa_2\to\infty$ for fixed $\bmu_1,\bmu_2\in\Spps$.

%-----------------------------------------------%
\section{Compositional data and a test of uniformity}
%-----------------------------------------------%

The square-root map relating the simplex and the nonnegative orthant \citep[e.g.,][]{Scealy2011} carries $\mathrm{vMF}_+$ on $\Spps$ to an equally tractable distribution on $\DeltaS\defin\{\by\in\Rpps:\sum_{j=1}^py_j=1\}$. We equip $\DeltaS$ with $\lambda_{p-1}(\rd\by)\defin\rd y_1\cdots\rd y_{p-1}$, the Lebesgue measure in the coordinates $(y_1,\ldots,y_{p-1})$, with $y_p=1-\sum_{j=1}^{p-1}y_j$.

\begin{proposition}\label{prp:simplex}
Let $\bX\sim\mathrm{vMF}_+(\bmu,\kappa)$ with $\bmu\in\Spp$ and $\kappa\geq0$. Consider the transformation $\bx\in\Spps\mapsto\bx^{\odot2}\in\DeltaS$. The induced density of $\bY\defin\bX^{\odot2}$ with respect to $\lambda_{p-1}$ is
\begin{align}
  f_{\mathrm{vMF}_\Delta}(\by;\bmu,\kappa)=2c_{\mathrm{vMF},p}(\kappa)\prod_{j=1}^p\left[y_j^{-1/2}\cosh(\kappa\mu_j\sqrt{y_j})\right],\quad\by\in\DeltaS.\label{eq:simplex}
\end{align}
\end{proposition}

We write $\mathrm{vMF}_\Delta(\bmu,\kappa)$ for the law \eqref{eq:simplex}. Note its Jacobian factor $\prod_jy_j^{-1/2}$ diverges as $y_j\to0$, so a composition with a zero has no finite density. This is an issue of the square-root map, whose Jacobian degenerates on $\partial\DeltaS$, while the density \eqref{eq:absvmfxi} is finite and smooth at the spherical representative $\bx=\sqrt{\by}$. Hence, likelihood inference could be conducted on $\Spp$, where representatives of compositions with zeros pose no issue.

Moments of $\mathrm{vMF}_\Delta(\bmu,\kappa)$ are even moments of $\mathrm{vMF}_+(\bmu,\kappa)$: since $\bY=\bX^{\odot2}$ with $\bX\sim\mathrm{vMF}_+(\bmu,\kappa)$, Proposition~\ref{prp:secondmom} gives $\mathrm{E}[Y_j]=\mathrm{E}[X_j^2]$, $\mathrm{E}[Y_j^2]=\mathrm{E}[X_j^4]$, and $\mathrm{E}[Y_jY_k]=\mathrm{E}[X_j^2X_k^2]$, from which $\mathrm{Var}[Y_j]$ and $\mathrm{Cov}[Y_j,Y_k]$ follow.

\begin{remark}
With respect to $\lambda_{p-1}$, the PPI model of \citet[Eq.~(3)]{Scealy2023} has density
\begin{align}
  f_{\mathrm{PPI}}(\by;\bA,\bb,\bbeta)=\frac{1}{c_{\mathrm{PPI}}(\bA,\bb,\bbeta)}\bigg(\prod_{j=1}^py_j^{\beta_j}\bigg)\exp\{\by^\top\bA\by+\bb^\top\by\},\quad\bbeta>-\bone_p,\label{eq:ppisimplex}
\end{align}
where $\bA$ is symmetric. For identifiability, the last row and column of $\bA$ and the last entry of $\bb$ may be set to zero. This family is related to $\mathrm{vMF}_\Delta$ but does not contain it for $\kappa>0$.
\end{remark}

\begin{remark}\label{rmk:kde}
For $\bX_1,\ldots,\bX_n\in\Spp$, the estimators of \citet[Eq.~(8)]{Li2023a}, with kernel $K(t)=e^{-t}$, and \citet[Theorem~4]{Yoon2025} are, on $\Spp$, the $\mathrm{vMF}_+$ mixture
\begin{align}
  \hat{f}_\kappa(\bx)=\frac{1}{n}\sum_{i=1}^nf_{\mathrm{vMF}_+}(\bx;\bX_i,\kappa)=\frac{2^pc_{\mathrm{vMF},p}(\kappa)}{n}\sum_{i=1}^n\prod_{j=1}^p\cosh(\kappa X_{ij}x_j),\label{eq:kde}
\end{align}
with the bandwidth $h$ entering as $\kappa=h^{-1}$ and $\kappa=h^{-2}$, respectively. Both evaluate each kernel as the sum \eqref{eq:absvmfsum}, which \citet[Section~2.4]{Yoon2025} approximate by its $p+1$ terms from $\Spp$ and its adjacent orthants. The product form \eqref{eq:kde} evaluates it exactly at cost $O(p)$. In addition, Proposition~\ref{prp:inner} gives $\|\hat{f}_\kappa\|_2^2$, so least-squares cross-validation for $\kappa$ is possible without numerical integration. On $\DeltaS$, the square-root kernel of \citet[Section~2.5]{Yoon2025} is \eqref{eq:simplex} with $\bmu=\bX_i$.
\end{remark}

%-----------------------------------------------%
\subsection{A test of uniformity}
\label{subsec:dirichlet}
%-----------------------------------------------%

For $\kappa=0$, \eqref{eq:simplex} reduces to $\by\mapsto\{\Gamma(p/2)/\pi^{p/2}\}\prod_{j=1}^py_j^{-1/2}$, the $\mathrm{Dirichlet}(1/2,\ldots,1/2)$ law. The square-root map thus embeds the symmetric Dirichlet as a member of $\mathrm{vMF}_\Delta$, carrying uniformity on $\Spp$ to a nonuniform symmetric Dirichlet on $\DeltaS$. This Dirichlet law is also produced by the PPI family with $\bbeta=-\bone_p/2$, $\bA=\zero$, and $\bb=\zero$ in \eqref{eq:ppisimplex}.

Testing $H_0:\kappa=0$ is thus a test both of $\mathrm{Dirichlet}(1/2,\ldots,1/2)$ on $\DeltaS$ and of uniformity on $\Spp$. No regular score test exists in $(\bmu,\kappa)$: since \eqref{eq:absvmfxi} is even in each $\xi_j$, it is a smooth function of $\bnu\defin\bxi^{\odot2}=\kappa^2\bmu^{\odot2}$, so the score in $(\bmu,\kappa)$ vanishes at $\kappa=0$. The parametrization $\bnu$ targets $H_0:\bnu=\zero$, where the score in $\bnu$ does not vanish.

\begin{proposition}\label{prp:scoretest}
Let $\bX_1,\ldots,\bX_n$ be i.i.d.\ $\mathrm{vMF}_+(\bmu,\kappa)$. The $\bnu$-score statistic for testing uniformity on $\Spp$ is
\begin{align*}
  T_n=\frac{p(p+2)}{2}n\bigg\|n^{-1}\sum_{i=1}^n\bX_i^{\odot2}-p^{-1}\bone_p\bigg\|^2,
\end{align*}
which satisfies $T_n\xrightarrow{d}\chi^2_{p-1}$ under $H_0:\kappa=0$.
\end{proposition}

Since $\bY=\bX^{\odot2}$, $T_n=\{p(p+2)/2\}n\|\bar{\bY}-p^{-1}\bone_p\|^2$ is a Rao score test of the symmetric Dirichlet null against mean-compositional departures from the barycenter. The test is not omnibus: as pointed out in Remark~\ref{rmk:secondmom}, $\mathrm{E}[\bX^{\odot2}]=p^{-1}\bone_p$ can happen for a nonuniform law.

\begin{remark}
The statistic $T_n$ has connections with the Bingham and Rayleigh tests of uniformity on $\Sp$ \citep[Sections~10.7.1 and 10.4.1]{Mardia1999a}. Writing $\bar{\bT}=n^{-1}\sum_{i=1}^n\bX_i\bX_i^\top$, $T_n=\{p(p+2)/2\}n\|\operatorname{diag}(\bar{\bT})-p^{-1}\bI_p\|_{\mathrm{F}}^2$ keeps the diagonal terms of the Bingham statistic $\{p(p+2)/2\}n\|\bar{\bT}-p^{-1}\bI_p\|_{\mathrm{F}}^2$, the change of degrees of freedom in the limit distribution from Bingham's $(p-1)(p+2)/2$ to $p-1$ reflecting the use of $\operatorname{diag}(\bar{\bT})$. In addition, $T_n$ can be seen as a folded, second-order analogue of the Rayleigh test, the score test against a $\mathrm{vMF}$ alternative that rejects for large $pn\|\bar{\bX}\|^2$, the test acting through $\overline{\bX^{\odot2}}$ rather than $\bar{\bX}$.
\end{remark}

%-----------------------------------------------%
\section{Applications to text corpora and compositional data}
\label{sec:application}
%-----------------------------------------------%

Mixtures of $\mathrm{vMF}$ distributions are standard models for $L^2$-normalized term vectors \citep{Banerjee2005,Hornik2014}. However, on $\Spp$, the $\mathrm{vMF}$ model is misspecified, as it spreads probability over all $2^p$ orthants of $\Sp$. We compare mixtures of $\mathrm{vMF}$, $\Spp$-renormalized $\mathrm{vMF}$ ($\mathrm{rvMF}$), and $\mathrm{vMF}_+$ distributions on text corpora and compositions, through their fitting capability and effectiveness of their highest-density regions when used as prediction regions.

%-----------------------------------------------%
\subsection{Data}
\label{subsec:data}
%-----------------------------------------------%

We consider $30$ datasets representative of different domains and of a wide range of sizes $(n,p)$, including high-dimensional and $p\gg n$ cases. They are split into three groups of ten: text corpora, compositions with zeros, and zero-free compositions. Table~\ref{tab:data} lists the datasets along with their basic descriptors. The text corpora are the CLUTO document-term matrices \citep{Karypis2003} used by \citet[Section~4.1 and Table~1]{Hornik2012}, each document being its vector of term frequencies normalized to unit length. The compositions $\by$ are mapped to $\Spp$ by $\bx=\sqrt{\by}$. In \texttt{Hydrochem}, the part H is converted to mg/L like the other parts. The compositions come from the R packages \texttt{ade4} \citep{Ade4Pkg}, \texttt{analogue} \citep{AnaloguePkg}, \texttt{archdata} \citep{ArchdataPkg}, \texttt{coda4microbiome} \citep{Coda4microbiomePkg}, \texttt{compositions} \citep{CompositionsPkg}, \texttt{microbiome} \citep{MicrobiomePkg}, \texttt{mvoutlier} \citep{MvoutlierPkg}, \texttt{pdfCluster} \citep{PdfClusterPkg}, \texttt{phyloseq} \citep{PhyloseqPkg}, \texttt{robCompositions} \citep{RobCompositionsPkg}, and \texttt{zCompositions} \citep{ZCompositionsPkg}. For all datasets, the components with zeros in every observation are removed before the normalization.

%-----------------------------------------------%
\subsection{Mixture models}
\label{subsec:mixtures}
%-----------------------------------------------%

A mixture of $\mathrm{vMF}$ distributions ($\mathrm{MvMF}$) has density $f_{\mathrm{MvMF}}(\bx)\defin\sum_{k=1}^K\pi_kf_{\mathrm{vMF}}(\bx;\bmu_k,\kappa_k)$ and is fitted by expectation-maximization, as implemented in the R package \texttt{movMF} \citep{Hornik2014}. We use its fit $\hat{f}_{\mathrm{MvMF}}$, with parameters $\{(\hat{\pi}_k, \hat{\bmu}_k, \hat{\kappa}_k)\}_{k=1}^K$ and log-likelihood $\hat{\ell}_{\mathrm{MvMF},K}$, as the starting point of expectation-maximization for the mixture of $\mathrm{vMF}_+$ distributions ($\mathrm{MvMF}_+$). Given the current fit, its expectation step computes the probabilities $\pi_{ik}$ that $\bX_i$ comes from the $k$th component, and its maximization step sets $\pi_k=n^{-1}\sum_{i=1}^n\pi_{ik}$ and computes $\hat{\bxi}_k=\arg\max_{\bxi\in\Rpp}\sum_{i=1}^n\pi_{ik}\log f_{\mathrm{vMF}_+}(\bX_i;\bxi)$ using the score of Proposition~\ref{prp:lik}, for $k=1,\ldots,K$. This gives the fit $\hat{f}_{\mathrm{MvMF}_+}$, with log-likelihood $\hat{\ell}_{\mathrm{MvMF}_+,K}$.

\begin{table}[!htbp]
  \centering
  \caption{Datasets, with their sample size $n$, dimension $p$ (after removing the components with zeros in all their entries), percentage of zero entries in the $n\times p$ data matrix, description, and source. For text corpora, the analyzed variables are $L^2$-normalized term frequencies. For compositions, parentheses indicate the compositional variable analyzed and its units.}
  \label{tab:data}
  \begin{footnotesize}
  \setlength{\tabcolsep}{3.5pt}
  \resizebox{\textwidth}{!}{%
  \begin{tabular}{lrrrll}
    \toprule
    Data & $n$ & $p$ & Zeros & Description & Source\\
    \midrule
    \multicolumn{6}{l}{\textit{Text corpora}}\\
    \texttt{tr11} & 414 & 6429 & 95.6 & TREC documents (9 topics) & \texttt{CLUTO}\\
    \texttt{tr31} & 927 & 10\,128 & 97.3 & TREC documents (7 topics) & \texttt{CLUTO}\\
    \texttt{re0} & 1504 & 2886 & 98.2 & Reuters-21578 economic newswire & \texttt{CLUTO}\\
    \texttt{k1a} & 2340 & 21\,839 & 99.3 & Yahoo! news web pages (WebACE) & \texttt{CLUTO}\\
    \texttt{cranmed} & 2431 & 31\,720 & 99.8 & Aeronautics and medical abstracts (SMART) & \texttt{CLUTO}\\
    \texttt{fbis} & 2463 & 2000 & 92.0 & FBIS foreign news (17 TREC topics) & \texttt{CLUTO}\\
    \texttt{la2} & 3075 & 19\,692 & 99.2 & Los Angeles Times news articles & \texttt{CLUTO}\\
    \texttt{reviews} & 4069 & 36\,746 & 99.5 & San Jose Mercury arts and food articles & \texttt{CLUTO}\\
    \texttt{new3} & 9558 & 70\,822 & 99.7 & TREC documents (44 topics) & \texttt{CLUTO}\\
    \texttt{ohscal} & 11\,162 & 11\,465 & 99.5 & MEDLINE medical abstracts (OHSUMED) & \texttt{CLUTO}\\
    \midrule
    \multicolumn{6}{l}{\textit{Compositions with zeros}}\\
    \texttt{oribatid} & 70 & 35 & 56.8 & Peat-moss cores (mite species, counts) & \texttt{ade4}\\
    \texttt{efsa} & 87 & 20 & 5.1 & European diets by population group (food groups, g/day) & \texttt{robCompositions}\\
    \texttt{LPdata} & 96 & 15 & 6.1 & Stream sediments, La Paloma (elements, $\mu$g/g) & \texttt{zCompositions}\\
    \texttt{HIV} & 155 & 60 & 34.8 & Gut microbiome, HIV study (genera, counts) & \texttt{coda4microbiome}\\
    \texttt{swapdiat} & 167 & 277 & 81.5 & Lakes, SWAP (diatom taxa, \pct) & \texttt{analogue}\\
    \texttt{enterotype} & 280 & 553 & 67.6 & Gut microbiome enterotypes (genera, proportions) & \texttt{phyloseq}\\
    \texttt{piosphere} & 378 & 87 & 82.4 & Watering points (plant species, relative cover) & \texttt{ade4}\\
    \texttt{oliveoil} & 572 & 8 & 1.2 & Italian olive oils (fatty acids, $0.01\pct$) & \texttt{pdfCluster}\\
    \texttt{perthi02} & 904 & 20 & 1.5 & Proteins (amino acids, counts) & \texttt{ade4}\\
    \texttt{atlas1006} & 1006 & 125 & 17.9 & Gut atlas (genera, signal; first sample per subject) & \texttt{microbiome}\\
    \midrule
    \multicolumn{6}{l}{\textit{Zero-free compositions}}\\
    \texttt{Aar} & 87 & 10 & 0.0 & Aar massif sediments by grain size (major oxides, wt\pct) & \texttt{compositions}\\
    \texttt{presid2002} & 94 & 16 & 0.0 & French presidential election (candidates, votes) & \texttt{ade4}\\
    \texttt{mafragh} & 97 & 3 & 0.0 & Mafragh marsh soils (clay, silt, and sand; fractions) & \texttt{ade4}\\
    \texttt{RBGlass2} & 105 & 11 & 0.0 & Romano-British glass (trace elements, ppm) & \texttt{archdata}\\
    \texttt{ageCatWorld} & 195 & 3 & 0.0 & Countries (population by age class, \pct) & \texttt{robCompositions}\\
    \texttt{Hydrochem} & 485 & 14 & 0.0 & River water, Llobregat basin (components, mg/L) & \texttt{compositions}\\
    \texttt{humus} & 617 & 35 & 0.0 & Kola project, O horizon (elements, mg/kg) & \texttt{mvoutlier}\\
    \texttt{trondelagO} & 756 & 53 & 0.0 & Tr{\o}ndelag soils, O horizon (elements, mg/kg) & \texttt{robCompositions}\\
    \texttt{Crohn} & 975 & 48 & 0.0 & Gut microbiome, Crohn's disease (genera, counts plus one) & \texttt{coda4microbiome}\\
    \texttt{gemas} & 2108 & 18 & 0.0 & GEMAS agricultural soils (elements, mg/kg) & \texttt{robCompositions}\\
    \bottomrule
  \end{tabular}}
  \end{footnotesize}
\end{table}

The renormalized mixture of $\mathrm{vMF}$ distributions ($\mathrm{MrvMF}$) divides $\hat{f}_{\mathrm{MvMF}}$ by its probability mass in $\Spp$, $\hat{P}_K=\sum_{k=1}^K\hat{\pi}_k\hat{p}_k$, with $\hat{p}_k$ that of its $k$th component, giving a density $\hat{f}_{\mathrm{MrvMF}}\defin\hat{f}_{\mathrm{MvMF}}/\hat{P}_K$ on $\Spp$. Its log-likelihood is $\hat{\ell}_{\mathrm{MvMF},K}-n\log\hat{P}_K$. Fitting the $\mathrm{MrvMF}$ directly, rather than renormalizing the $\mathrm{MvMF}$ fit, is challenging: while it is viable to compute $\hat{P}_K$ once through the importance sampling described next, it is expensive and unstable to optimize over. Hence, the $\mathrm{MrvMF}$ represents what a practitioner would realistically do to fit a flexible density on~$\Spp$.

The probability $\hat{p}_k=\Prob{\bZ_k\in\Spp}$, with $\bZ_k\sim\mathrm{vMF}(\hat{\bmu}_k,\hat{\kappa}_k)$, has no closed form. We approximate it by importance sampling, writing $(\bZ,\bmu,\kappa)$ for $(\bZ_k,\hat{\bmu}_k,\hat{\kappa}_k)$. Let $a>0$ and $\bV$ be a $\mathcal{N}_p(a\bmu,\bI_p)$ truncated to $\Rpp$, i.e., with independent marginal distribution functions $x\mapsto{\{\Phi(x-a\mu_j)-\Phi(-a\mu_j)\}/\Phi(a\mu_j)}$, $x\geq0$, $j=1,\ldots,p$, and $\Phi$ the standard normal distribution function. The vector $\bV$ is straightforward to sample using the inverse method. By \citet[p.~381]{Pukkila1988}, $\bV/\|\bV\|$ has density $\rho(\bx)\defin(2\pi)^{-p/2}e^{-a^2/2}m_p(a\bmu^\top\bx)/\prod_{j=1}^p\Phi(a\mu_j)$ on $\Spp$, with $m_p(s)\defin\int_0^\infty r^{p-1}e^{-r^2/2+sr}\,\rd r$. Therefore, with $T\defin\bmu^\top\bV/\|\bV\|$,
\begin{align*}
  \Prob{\bZ\in\Spp}&=\mathrm{E}\bigg[\frac{c_{\mathrm{vMF},p}(\kappa)e^{\kappa T}}{\rho(\bV/\|\bV\|)}\bigg]\\
  &=c_{\mathrm{vMF},p}(\kappa)(2\pi)^{p/2}e^{a^2/2}\prod_{j=1}^p\Phi(a\mu_j)\,\mathrm{E}[w(T)],\qquad w(t)\defin\frac{e^{\kappa t}}{m_p(at)}.
\end{align*}
We use the recurrence $m_{p+1}(s)=sm_p(s)+(p-1)m_{p-1}(s)$, with $m_1(s)=(2\pi)^{1/2}e^{s^2/2}\Phi(s)$ and $m_2(s)=1+sm_1(s)$, to evaluate $w$. The integrand of $m_p(a\bmu^\top\bx)$ is, up to a constant, the density of $(\|\bV\|,\bV/\|\bV\|)$ at $(r,\bx)$. Thus, given $\|\bV\|$, $\bV/\|\bV\|$ has density proportional to $\bx\mapsto e^{a\|\bV\|\bmu^\top\bx}$ on $\Spp$, that of $\bZ$ given $\bZ\in\Spp$ if $a\|\bV\|=\kappa$. We take the $a>0$ solving $a^2\mathrm{E}[\|\bV\|^2]=\kappa^2$, where $\mathrm{E}[\|\bV\|^2]=p+a^2+a\sum_{j=1}^p\mu_j\phi(a\mu_j)/\Phi(a\mu_j)$, with $\phi$ the standard normal density, so that $a\|\bV\|$ concentrates near $\kappa$ and the weights $w(T)$ are nearly constant.

%-----------------------------------------------%
\subsection{Experimental setup}
\label{subsec:setup}
%-----------------------------------------------%

We split each dataset of Table~\ref{tab:data} at random into training, calibration, and test parts with $60\pct$, $20\pct$, and $20\pct$ of the observations and sizes $n_{\mathrm{tr}}$, $n_{\mathrm{ca}}$, and $n_{\mathrm{te}}$, respectively. On the training part, we fit mixtures with $K=1,2,3,4,6,8,12,16,\ldots$ components (powers of two and midpoints between them). At each $K$, the $\mathrm{MvMF}$ fit is the best of $25$ runs of \texttt{movMF} from random starts, discarding the runs that end in an error or with a component collapsing (identified as $\hat{\kappa}_k>10^{10}$). We increase $K$ until the BIC of the $\mathrm{MvMF}$ increases, all the runs at $K$ are discarded, or $K$ would exceed $n_{\mathrm{tr}}/5$ (i.e., fewer than five observations per component on average). The three mixture models are fitted at the $K$ with the lowest BIC of the $\mathrm{MvMF}$, a choice favoring the $\mathrm{MvMF}$ fit. With the same $K$, the three fits have the same number of parameters, $Kp+K-1$, so we compare their log-likelihoods directly. Each $\hat{p}_k$ approximation for the $\mathrm{MrvMF}$ uses $5000$ draws of $\bV$.

The regions of Section~\ref{subsec:hdrs} extend to the plug-in highest-density regions of the three mixtures, with thresholds estimated from the training observations $\bX_1^{(\mathrm{tr})},\ldots,\bX_{n_{\mathrm{tr}}}^{(\mathrm{tr})}$ \citep[Section~3.2]{Hyndman1996}:
\begin{gather*}
  \widehat{R}_\alpha\defin\{\hat{f}_{\mathrm{MvMF}_+}\geq\hat{h}_R\}\subset\Spp,\enskip\widehat{C}_\alpha\defin\{\hat{f}_{\mathrm{MvMF}}\geq\hat{h}_C\}\subset\Sp,\\
  \widehat{C}^+_\alpha\defin\{\hat{f}_{\mathrm{MrvMF}}\geq\hat{h}_{C^+}\}\subset\Spp,
\end{gather*}
where $\hat{h}_R$, $\hat{h}_C$, and $\hat{h}_{C^+}$ are the $\lfloor n_{\mathrm{tr}}\alpha\rfloor$th smallest values of $\{\hat{f}(\bX_i^{(\mathrm{tr})})\}_{i=1}^{n_{\mathrm{tr}}}$ for each fit $\hat{f}$. Unlike the regions $C_\alpha\cap\Spp$ and $C^+_\alpha$ of Section~\ref{subsec:hdrs}, whose thresholds are quantiles of different laws and which differ (Fig.~\ref{fig:regionshape}), $\widehat{C}^+_\alpha=\widehat{C}_\alpha\cap\Spp$, since $\hat{f}_{\mathrm{MrvMF}}=\hat{f}_{\mathrm{MvMF}}/\hat{P}_K$ and $\hat{h}_{C^+}=\hat{h}_C/\hat{P}_K$. To evaluate the coverage of the three regions, we compute the proportion of the non-training observations ($n_{\mathrm{ca}}+n_{\mathrm{te}}$) inside them.

Due to lack of fit or overfitting, these plug-in regions need not attain their nominal level on new observations. Therefore, we also use conformal prediction \citep[Sections~2 and 3.1]{Lei2013}, with the thresholds $\hat{h}_R$, $\hat{h}_C$, and $\hat{h}_{C^+}$ now being the $\lfloor(n_{\mathrm{ca}}+1)\alpha\rfloor$th smallest values of $\{\hat{f}(\bX_i^{(\mathrm{ca})})\}_{i=1}^{n_{\mathrm{ca}}}$, which give regions that cover a new observation with probability at least $1-\alpha$ whatever the fit \citep[Algorithm~1 and Lemma~1]{Lei2015}. We evaluate the conformal coverage by assessing the proportion of the test part $\{\bX_i^{(\mathrm{te})}\}_{i=1}^{n_{\mathrm{te}}}$ inside the regions.

The volumes of the regions are estimated by importance sampling with $20\,000$ draws. For a region $A=\{\hat{f}\geq\hat{h}\}$ of a mixture fit $\hat{f}=\sum_{k=1}^K\hat{\pi}_k\hat{f}_k$, the volume is $\spm(A)=\mathrm{E}[1_{\{\bY\in A\}}/q(\bY)]$ for $\bY\sim q$ and any density $q$ positive on $A$. We take $q=K^{-1}\sum_{k=1}^Kq_k$, with $q_k$ a density with direction $\hat{\bmu}_k$ and a concentration $\eta^*_k$ at which $\mathrm{P}\big[\hat{\pi}_k\hat{f}_k(\bY_k)\geq\hat{h}\big]\approx1/2$ for $\bY_k\sim q_k$, which a one-dimensional search finds from pilot draws of $q_k$. Each $q_k$ is $\mathrm{vMF}_+$ for $\widehat{R}_\alpha$, $\mathrm{vMF}$ for $\widehat{C}_\alpha$, and the law of $\bV/\|\bV\|$ above, with $a$ taken at $\eta^*_k$, for $\widehat{C}^+_\alpha$.

\begin{table}[!htbp]
  \centering
  \caption{Comparative performance of the $\mathrm{MvMF}$, $\mathrm{MrvMF}$, and $\mathrm{MvMF}_+$ fits on the datasets of Table~\ref{tab:data}. From left to right, columns contain: number $K$ of components, selected as in Section~\ref{subsec:setup}; increment $\Delta$ of the log-likelihood per observation of the $\mathrm{MvMF}_+$ fit over those of the $\mathrm{MvMF}$ and $\mathrm{MrvMF}$ fits, on the training part; percentage coverage of the plug-in and conformal regions $\widehat{C}^+_\alpha$ (the same as that of $\widehat{C}_\alpha$) and $\widehat{R}_\alpha$; and $\log_{10}$-volumes of $\widehat{C}_\alpha$ and $\widehat{C}^+_\alpha$ relative to that of $\widehat{R}_\alpha$. The nominal level for prediction regions is $90\pct$ ($\alpha=0.10$).}
  \label{tab:orthant}
  \begin{footnotesize}
  \setlength{\tabcolsep}{3.5pt}
  \begin{tabular}{lr@{\hspace{5pt}}rr@{\hspace{5pt}}ccrr@{\hspace{5pt}}ccrr}
    \toprule
    & & & & \multicolumn{4}{c}{Plug-in regions} & \multicolumn{4}{c}{Conformal regions}\\
    \cmidrule(lr){5-8}\cmidrule(lr){9-12}
    & & \multicolumn{2}{c}{Log-likelihood$/n_{\mathrm{tr}}$} & \multicolumn{2}{c}{Coverage} & \multicolumn{2}{c}{$\log_{10}$-Volume} & \multicolumn{2}{c}{Coverage} & \multicolumn{2}{c}{$\log_{10}$-Volume}\\
    \cmidrule(lr){3-4}\cmidrule(lr){5-6}\cmidrule(lr){7-8}\cmidrule(lr){9-10}\cmidrule(lr){11-12}
    Data & $K$ & $\Delta\mathrm{MvMF}$ & $\Delta\mathrm{MrvMF}$ & $\widehat{C}^+_\alpha$ & $\widehat{R}_\alpha$ & $\widehat{C}_\alpha/\widehat{R}_\alpha$ & $\widehat{C}^+_\alpha/\widehat{R}_\alpha$ & $\widehat{C}^+_\alpha$ & $\widehat{R}_\alpha$ & $\widehat{C}_\alpha/\widehat{R}_\alpha$ & $\widehat{C}^+_\alpha/\widehat{R}_\alpha$\\
    \midrule
    \multicolumn{12}{l}{\textit{Text corpora}}\\
    \texttt{tr11} & 4 & $4361.2$ & $425.6$ & $84.9$ & $86.7$ & $1882.8$ & $109.6$ & $94.0$ & $92.8$ & $1874.9$ & $87.0$\\
    \texttt{tr31} & 8 & $6913.0$ & $592.4$ & $80.5$ & $83.8$ & $2974.2$ & $164.6$ & $93.5$ & $96.8$ & $2982.0$ & $95.1$\\
    \texttt{re0} & 16 & $1974.1$ & $200.3$ & $87.2$ & $87.5$ & $855.7$ & $45.3$ & $87.4$ & $86.7$ & $860.2$ & $45.7$\\
    \texttt{k1a} & 16 & $15\,045.7$ & $931.2$ & $87.1$ & $86.4$ & $6525.4$ & $259.5$ & $93.8$ & $93.6$ & $6523.9$ & $233.4$\\
    \texttt{cranmed} & 8 & $21\,950.8$ & $657.9$ & $84.7$ & $84.8$ & $9529.2$ & $93.8$ & $94.2$ & $94.2$ & $9523.8$ & $45.1$\\
    \texttt{fbis} & 24 & $1325.4$ & $270.9$ & $84.6$ & $85.4$ & $581.3$ & $35.7$ & $87.2$ & $88.8$ & $577.8$ & $26.5$\\
    \texttt{la2} & 16 & $13\,567.2$ & $825.8$ & $83.5$ & $83.9$ & $5879.0$ & $247.8$ & $92.7$ & $92.2$ & $5877.6$ & $203.5$\\
    \texttt{reviews} & 24 & $25\,371.0$ & $1250.9$ & $85.9$ & $85.9$ & $11\,029.1$ & $245.9$ & $90.3$ & $89.6$ & $11\,027.9$ & $174.7$\\
    \texttt{new3} & 64 & $48\,952.8$ & $1402.2$ & $86.0$ & $85.8$ & $21\,289.3$ & $602.0$ & $91.2$ & $91.2$ & $21\,300.9$ & $532.3$\\
    \texttt{ohscal} & 32 & $7911.0$ & $369.5$ & $87.7$ & $87.5$ & $3439.4$ & $74.8$ & $88.7$ & $88.5$ & $3442.3$ & $66.8$\\
    \midrule
    \multicolumn{12}{l}{\textit{Compositions with zeros}}\\
    \texttt{oribatid} & 6 & $15.0$ & $5.3$ & $71.4$ & $64.3$ & $7.6$ & $2.3$ & $92.9$ & $92.9$ & $6.9$ & $0.7$\\
    \texttt{efsa} & 8 & $1.5$ & $0.4$ & $64.7$ & $64.7$ & $0.8$ & $0.0$ & $94.1$ & $94.1$ & $1.9$ & $0.5$\\
    \texttt{LPdata} & 8 & $1.2$ & $0.6$ & $94.7$ & $97.4$ & $0.9$ & $0.1$ & $78.9$ & $78.9$ & $0.8$ & $0.3$\\
    \texttt{HIV} & 4 & $21.4$ & $8.3$ & $79.0$ & $77.4$ & $10.0$ & $3.2$ & $96.8$ & $93.5$ & $11.9$ & $2.3$\\
    \texttt{swapdiat} & 6 & $163.7$ & $33.7$ & $65.2$ & $68.2$ & $68.7$ & $6.6$ & $90.9$ & $90.9$ & $73.9$ & $3.8$\\
    \texttt{enterotype} & 12 & $342.0$ & $120.5$ & $80.4$ & $80.4$ & $156.8$ & $6.7$ & $94.6$ & $94.6$ & $156.4$ & $4.0$\\
    \texttt{piosphere} & 24 & $52.5$ & $9.2$ & $78.3$ & $71.7$ & $23.8$ & $4.5$ & $89.5$ & $90.8$ & $24.2$ & $1.4$\\
    \texttt{oliveoil} & 12 & $0.1$ & $0.1$ & $87.3$ & $87.3$ & $0.1$ & $0.1$ & $96.5$ & $97.4$ & $0.2$ & $0.0$\\
    \texttt{perthi02} & 16 & $0.2$ & $0.1$ & $89.0$ & $89.2$ & $0.1$ & $0.0$ & $95.0$ & $94.5$ & $0.2$ & $0.2$\\
    \texttt{atlas1006} & 24 & $38.5$ & $9.4$ & $85.1$ & $84.8$ & $19.6$ & $3.4$ & $88.1$ & $87.1$ & $20.3$ & $3.3$\\
    \midrule
    \multicolumn{12}{l}{\textit{Zero-free compositions}}\\
    \texttt{Aar} & 8 & $0.0$ & $0.0$ & $82.4$ & $82.4$ & $0.0$ & $0.0$ & $94.1$ & $94.1$ & $0.1$ & $0.0$\\
    \texttt{presid2002} & 8 & $0.0$ & $0.0$ & $60.5$ & $60.5$ & $0.0$ & $0.0$ & $89.5$ & $89.5$ & $0.0$ & $0.0$\\
    \texttt{mafragh} & 3 & $0.0$ & $0.0$ & $84.2$ & $84.2$ & $0.0$ & $0.0$ & $84.2$ & $84.2$ & $0.0$ & $0.0$\\
    \texttt{RBGlass2} & 6 & $0.0$ & $0.0$ & $83.3$ & $83.3$ & $0.0$ & $0.0$ & $100.0$ & $100.0$ & $0.0$ & $-0.1$\\
    \texttt{ageCatWorld} & 6 & $0.0$ & $0.0$ & $79.5$ & $79.5$ & $0.0$ & $0.0$ & $97.4$ & $97.4$ & $0.0$ & $0.0$\\
    \texttt{Hydrochem} & 24 & $1.7$ & $0.3$ & $81.4$ & $84.5$ & $0.9$ & $0.1$ & $87.6$ & $83.5$ & $1.3$ & $0.5$\\
    \texttt{humus} & 24 & $9.6$ & $3.0$ & $87.0$ & $87.0$ & $5.6$ & $1.4$ & $91.1$ & $90.2$ & $5.9$ & $1.4$\\
    \texttt{trondelagO} & 32 & $20.9$ & $5.7$ & $83.1$ & $83.4$ & $10.5$ & $1.9$ & $86.1$ & $84.1$ & $10.9$ & $2.0$\\
    \texttt{Crohn} & 16 & $19.3$ & $7.1$ & $87.7$ & $85.9$ & $9.8$ & $3.2$ & $91.3$ & $89.7$ & $9.4$ & $2.7$\\
    \texttt{gemas} & 64 & $2.1$ & $0.8$ & $86.0$ & $85.4$ & $1.6$ & $0.5$ & $92.2$ & $92.4$ & $1.8$ & $0.5$\\
    \bottomrule
  \end{tabular}
  \end{footnotesize}
\end{table}

%-----------------------------------------------%
\subsection{Results}
\label{subsec:results}
%-----------------------------------------------%

Table~\ref{tab:orthant} gives the results. The $\mathrm{MvMF}_+$ fit has the highest or effectively equal log-likelihood in all the datasets. In the text corpora, the $\mathrm{MrvMF}$ recovers most of what the $\mathrm{MvMF}$ loses, yet the $\mathrm{MvMF}_+$ still improves the log-likelihood per observation of the $\mathrm{MrvMF}$ by $200$ to $1402$. It improves it by $0.1$ to $120.5$ in the compositions with zeros, and by $0.3$ to $7.1$ in five of the zero-free ones, with ties in the other five. Gains are small when the data lie deep inside $\Spp$ relative to the spread of the components, where by \eqref{eq:gofgap} the $\mathrm{vMF}_+$ and $\mathrm{vMF}$ nearly coincide. Hence, the gains over the $\mathrm{MrvMF}$ come mainly from the zero entries. As \eqref{eq:gofgap} holds for each component, $f_{\mathrm{MvMF}_+}(\bx)\geq2^{k(\bx)}f_{\mathrm{MvMF}}(\bx)$ for mixtures with the same weights and component parameters. This lower bound carries to the $\mathrm{MvMF}_+$ fit started from the $\mathrm{MvMF}$ fit, as expectation-maximization does not decrease the likelihood,~so
\begin{align*}
  \hat{\ell}_{\mathrm{MvMF}_+,K}-\hat{\ell}_{\mathrm{MrvMF},K}=&\;\hat{\ell}_{\mathrm{MvMF}_+,K}-\big(\hat{\ell}_{\mathrm{MvMF},K}-n_{\mathrm{tr}}\log\hat{P}_K\big)\\
  \geq&\;\log2\sum_{i=1}^{n_{\mathrm{tr}}}k(\bX_i^{(\mathrm{tr})})+n_{\mathrm{tr}}\log\hat{P}_K.
\end{align*}
This bound explains the gain over the $\mathrm{MrvMF}$ at the selected $K$ in most datasets with zeros.

The plug-in regions cover $80.5$ to $87.7\pct$ of the held-out documents and $60.5$ to $97.4\pct$ of the held-out compositions, and the conformal ones $86.7$ to $96.8\pct$ of the test documents and $78.9$ to $100.0\pct$ of the test compositions, around the nominal level, with the wider spread of the smaller test parts. In the text corpora, $\widehat{C}_\alpha$ is $10^{581}$ to $10^{21\,289}$ times larger than $\widehat{R}_\alpha$, as it spreads over the $2^p$ orthants of $\Sp$, a factor $2^p=10^{p\log_{10}2}\approx10^{0.30p}$. Its part $\widehat{C}^+_\alpha$ in $\Spp$ is still $10^{36}$ to $10^{602}$ times larger than $\widehat{R}_\alpha$, and $10^{26.5}$ to $10^{532}$ at equal coverage. In the compositions, $\widehat{C}^+_\alpha$ is larger than $\widehat{R}_\alpha$ by factors up to $10^{6.7}$, and $10^{4.0}$ at equal coverage, and almost equal to it, within $26\pct$, in $9$ of them, and within $21\pct$ in $6$ at equal coverage.

The differences between the $\mathrm{vMF}$ and $\mathrm{vMF}_+$ in likelihood and prediction regions affect clustering and classification less, as these compare the component densities with each other rather than use their values: by \eqref{eq:gofgap}, the factor $2$ of each zero entry is common to all the components and cancels in their ratios.

%-----------------------------------------------%
\section{Discussion}
%-----------------------------------------------%

Folding a spherical density onto $\Spp$ usually leaves a $2^p$-term sum. The $\mathrm{vMF}$ exponent is exceptional: componentwise separability collapses the sum to $\prod_{j=1}^p\cosh(\kappa\mu_jx_j)$. Quadratic families such as Watson, Bingham, or Kent do not share this simplification on $\Spp$.

On the simplex, $\mathrm{vMF}_\Delta$ is obtained through a square-root map that ports properties of $\mathrm{vMF}_+$ on $\Spp$, such as moments, to $\DeltaS$. Alternatively, the radial projection $\bx\mapsto\bx/\|\bx\|_1$ \citep[Section~2.1]{Yoon2025}, which preserves the ratios between components, carries $\mathrm{vMF}_+$ to a law on $\DeltaS$ with density $\by\mapsto f_{\mathrm{vMF}_+}(\by/\|\by\|_2;\bmu,\kappa)\|\by\|_2^{-p}$ with respect to $\lambda_{p-1}$, whose properties are to be studied. Bandwidth selection for the tractable folded kernel density estimator of Remark~\ref{rmk:kde} also deserves a study of its own, particularly since Proposition~\ref{prp:inner} can be extended by bilinearity.

Letting $\bxi$ depend on covariates would give a regression model for directions on $\Spp$ with a $\mathrm{vMF}_+$ response distribution and associated exact likelihood. As a kernel for Bayesian nonparametric mixtures, $\mathrm{vMF}_+$ would offer an alternative to the projected gamma kernels of \citet{Geneyro2024PositiveOrthant}, one whose density is finite and positive at observations with zero entries.

%-----------------------------------------------%
\section*{Supplementary materials}
%-----------------------------------------------%

The supplementary materials contain the proofs of the results of the paper. The GitHub repository \url{https://github.com/egarpor/foldedvmf} contains the data and the code that implements the folded von Mises--Fisher distribution and regenerates all the figures, tables, and numerical values in the paper.

%-----------------------------------------------%
\section*{Acknowledgments}
%-----------------------------------------------%

The first author acknowledges support from grant PCI2024-155058-2, funded by MICIU/\-AEI/\-10.13039/\-501100011033. The second author acknowledges support from a Faculty Development Leave awarded by Texas A\&M University--Corpus Christi and the hospitality of the Department of Statistics at Universidad Carlos III de Madrid. The input of Jacob Harris at early stages, within his MSc thesis supervised by both authors, is acknowledged.

%-----------------------------------------------%
\section*{Declaration of the use of generative AI}
%-----------------------------------------------%

During the preparation of this work the authors used Claude Code (Anthropic) in order to prototype implementations and draft the manuscript. After using this tool the authors reviewed and edited the content as necessary and take full responsibility for the content of the publication.

% \bibliographystyle{apalike}
% \bibliography{DirectionalStats,no-DirectionalStats,SM}

\fi

\ifsupplement

\makesupplementtitle

\begin{abstract}
  This supplement contains the proofs of the results in the paper, along with the required lemmata.
\end{abstract}
\printkeywords

\appendix

%-----------------------------------------------%
\section{Lemmata}
%-----------------------------------------------%

Three lemmas are used in the proofs: the closed-form cosh-product integral on $\Spp$, the moments of the $\mathrm{vMF}$ law up to fourth order, and an integration formula on $\Sp$ that links $\Spp$ with $\DeltaS$. Throughout, $\mathbb{S}^0=\{-1,1\}$ carries the counting measure $\sigma_0$.

\begin{lemma}\label{lem:cosh}
For $p\geq1$ and every $\ba\in\R^p$,
\begin{align}
  \int_{\Spp}\prod_{j=1}^p\cosh(a_jx_j)\,\spm(\rd\bx)=\big\{2^pc_{\mathrm{vMF},p}(\|\ba\|)\big\}^{-1}.\label{eq:coshint}
\end{align}
\end{lemma}

\begin{lemma}\label{lem:even}
Let $\bZ\sim\mathrm{vMF}(\bxi)$ with $\kappa\defin\|\bxi\|>0$, and let
\begin{align*}
  D_m(\kappa)\defin\frac{I_{p/2-1+m}(\kappa)}{\kappa^mI_{p/2-1}(\kappa)},\quad m\in\N_0,
\end{align*}
so that $D_0(\kappa)=1$ and $D_1(\kappa)=A_p(\kappa)/\kappa$. Then $\partial_{\bxi}\log c_{\mathrm{vMF},p}(\|\bxi\|)=-\mathrm{E}[\bZ]=-D_1(\kappa)\bxi$, $\mathrm{E}[\bZ\bZ^\top]=D_1(\kappa)\bI_p+D_2(\kappa)\bxi\bxi^\top$, and, for $j\neq k$,
\begin{align*}
  \mathrm{E}[Z_j^4]=&\;3D_2(\kappa)+6\xi_j^2D_3(\kappa)+\xi_j^4D_4(\kappa),\\
  \mathrm{E}[Z_j^2Z_k^2]=&\;D_2(\kappa)+(\xi_j^2+\xi_k^2)D_3(\kappa)+\xi_j^2\xi_k^2D_4(\kappa).
\end{align*}
The even moments of $\bX=|\bZ|\sim\mathrm{vMF}_+(\bxi)$ are those of $\bZ$.
\end{lemma}

\begin{lemma}\label{lem:ball}
For $p\geq2$ and every integrable $f$ on $\Sp$,
\begin{align}
  \int_{\Sp}f(\bx)\,\spm(\rd\bx)=\int_{\mathbb{B}^{p-1}}\{f(\bx_{-p},|x_p|)+f(\bx_{-p},-|x_p|)\}\,|x_p|^{-1}\,\rd\bx_{-p},\label{eq:ballint}
\end{align}
where $\bx_{-p}\defin(x_1,\ldots,x_{p-1})^\top$, $|x_p|=(1-\|\bx_{-p}\|^2)^{1/2}$, $f(\bx_{-p},\pm|x_p|)\defin f\{(\bx_{-p}^\top,\pm|x_p|)^\top\}$, and $\mathbb{B}^{p-1}\defin\{\bu\in\R^{p-1}:\|\bu\|\leq1\}$. In addition, for every integrable $f$ on $\Spp$,
\begin{align}
  \int_{\Spp}f(\bx)\,\spm(\rd\bx)=\int_{\DeltaS}\frac{f(\sqrt{\by})}{2^{p-1}\prod_{j=1}^p\sqrt{y_j}}\,\lambda_{p-1}(\rd\by).\label{eq:spheresimplex}
\end{align}
\end{lemma}

\begin{proof}[Proof of Lemma~\ref{lem:cosh}]
The derivation of \eqref{eq:absvmf2} holds for every $\bmu\in\Sp$ and $\kappa\geq0$, and also for $p=1$ under the counting measure. The density \eqref{eq:absvmf2} with $\kappa\bmu=\ba$ integrates to one on $\Spp$, which~is~\eqref{eq:coshint}.
\end{proof}

\begin{proof}[Proof of Lemma~\ref{lem:even}]
Let $h(\bxi)\defin\int_{\Sp}e^{\bxi^\top\bz}\,\spm(\rd\bz)=\{c_{\mathrm{vMF},p}(\kappa)\}^{-1}$. Differentiating under the integral, for every $\ba\in\N_0^p$,
\begin{align}
  \mathrm{E}\Big[\prod_{j=1}^pZ_j^{a_j}\Big]=\frac{\partial^{\ba}_{\bxi}h(\bxi)}{h(\bxi)}.\label{eq:momh}
\end{align}
In particular, $\partial_{\bxi}\log c_{\mathrm{vMF},p}(\|\bxi\|)=-\partial_{\bxi}h(\bxi)/h(\bxi)=-\mathrm{E}[\bZ]$. Since $X_j^{2a_j}=Z_j^{2a_j}$, folding preserves the even moments.

The function $h$ is radial: $h(\bxi)=(2\pi)^{p/2}\kappa^{-\nu}I_\nu(\kappa)\indef\tilde{h}(\kappa^2/2)$, with $\nu=p/2-1$. Since $\rd/\rd(\kappa^2/2)=\kappa^{-1}\rd/\rd\kappa$ by $\rd(\kappa^2/2)/\rd\kappa=\kappa$, the identity $(\kappa^{-1}\rd/\rd\kappa)^m\{\kappa^{-\nu}I_\nu(\kappa)\}=\kappa^{-\nu-m}I_{\nu+m}(\kappa)$ \citep[Eq.~10.29.4]{NIST:DLMF|SM} gives $\tilde{h}^{(m)}(\kappa^2/2)=(2\pi)^{p/2}\kappa^{-\nu-m}I_{\nu+m}(\kappa)=D_m(\kappa)h(\bxi)$, $m\in\N_0$. As $\partial_{\xi_j}\tilde{h}^{(r)}(\|\bxi\|^2/2)=\xi_j\tilde{h}^{(r+1)}(\|\bxi\|^2/2)$, with the derivatives of $\tilde{h}$ evaluated at $\|\bxi\|^2/2$ and $j\neq k$,
\begin{align*}
  \partial_{\xi_j}h=&\;\xi_j\tilde{h}',\qquad\partial^2_{\xi_j}h=\tilde{h}'+\xi_j^2\tilde{h}'',\qquad\partial_{\xi_j}\partial_{\xi_k}h=\xi_j\xi_k\tilde{h}'',\qquad\partial^3_{\xi_j}h=3\xi_j\tilde{h}''+\xi_j^3\tilde{h}^{(3)},\\
  \partial^4_{\xi_j}h=&\;3\tilde{h}''+6\xi_j^2\tilde{h}^{(3)}+\xi_j^4\tilde{h}^{(4)},\qquad\partial^2_{\xi_j}\partial^2_{\xi_k}h=\tilde{h}''+(\xi_j^2+\xi_k^2)\tilde{h}^{(3)}+\xi_j^2\xi_k^2\tilde{h}^{(4)}.
\end{align*}
Dividing by $h(\bxi)$ and using $\tilde{h}^{(m)}/h=D_m(\kappa)$, \eqref{eq:momh} gives the stated moments.
\end{proof}

\begin{proof}[Proof of Lemma~\ref{lem:ball}]
For $\bv\in\Sp$, the tangent-normal decomposition $\bx=t\bv+(1-t^2)^{1/2}\bB_{\bv}\bga$ in the form of \citet[Lemma~2]{Garcia-Portugues2013b|SM}, with $t=\bv^\top\bx\in[-1,1]$, $\bga\in\mathbb{S}^{p-2}$, and $\bB_{\bv}$ a $p\times(p-1)$ matrix whose columns complement $\bv$ to an orthonormal basis in $\R^p$, gives
\begin{align}
  \spm(\rd\bx)=(1-t^2)^{(p-3)/2}\,\rd t\,\sigma_{p-2}(\rd\bga).\label{eq:tannorm}
\end{align}
For $\bv=\be_p$, we take $\bB_{\be_p}=(\be_1,\ldots,\be_{p-1})$, so that $t=x_p$ and $\bx_{-p}=r\bga$, with $r=\|\bx_{-p}\|=(1-t^2)^{1/2}$. On each hemisphere $\{\pm x_p>0\}$, $(r,\bga)$ are polar coordinates of $\bx_{-p}$ in the interior of $\mathbb{B}^{p-1}$. Therefore,
\begin{align*}
  \rd\bx_{-p}=r^{p-2}\,\rd r\,\sigma_{p-2}(\rd\bga)=|t|(1-t^2)^{(p-3)/2}\,\rd t\,\sigma_{p-2}(\rd\bga)=|x_p|\,\spm(\rd\bx),
\end{align*}
where the first equality is the change of variables for polar coordinates, the second follows from $|\rd r/\rd t|=|t|(1-t^2)^{-1/2}$, and the third is \eqref{eq:tannorm}. Adding both hemispheres gives \eqref{eq:ballint}, since $\{x_p=0\}$ is $\spm$-null.

Extending $f$ by zero outside $\Spp$ and writing $\mathbb{B}^{p-1}_+\defin\{\bu\in\mathbb{B}^{p-1}:\bu\geq\zero\}$, the right-hand side of \eqref{eq:ballint} reduces to $\int_{\mathbb{B}_+^{p-1}}f(\bx)x_p^{-1}\,\rd\bx_{-p}$. The change of variables $\by_{-p}=\bx_{-p}^{\odot2}$ gives $x_p=(1-\|\bx_{-p}\|^2)^{1/2}=(1-\sum_{j=1}^{p-1}y_j)^{1/2}=y_p^{1/2}$, hence $\bx=\sqrt{\by}$. Since $\rd x_j=\rd y_j/(2y_j^{1/2})$ for $j=1,\ldots,p-1$, $x_p^{-1}\,\rd\bx_{-p}=\lambda_{p-1}(\rd\by)/\{2^{p-1}\prod_{j=1}^p\sqrt{y_j}\}$, yielding \eqref{eq:spheresimplex}. Note the change of variables actually maps the interior of $\mathbb{B}^{p-1}_+$ to $\DeltaS$, but the boundary of $\mathbb{B}^{p-1}_+$ is Lebesgue-null.
\end{proof}

%-----------------------------------------------%
\section{Proofs of the main results}
%-----------------------------------------------%

\begin{proof}[Proof of Proposition~\ref{prp:identif}]
Suppose $f_{\mathrm{vMF}_+}(\bx;\bxi)=f_{\mathrm{vMF}_+}(\bx;\bxi')$ for all $\bx\in\Spp$. Fix $j\neq k$ and restrict the equality to $\bx_\theta=\cos\theta\,\be_j+\sin\theta\,\be_k$, $\theta\in[0,\pi/2]$. By \eqref{eq:absvmfxi},
\begin{align*}
  c\cosh(\xi_j\cos\theta)\cosh(\xi_k\sin\theta)=c'\cosh(\xi'_j\cos\theta)\cosh(\xi'_k\sin\theta),
\end{align*}
where $c=2^pc_{\mathrm{vMF},p}(\|\bxi\|)$ and analogously for $c'$. These are entire functions of $\theta$ that agree on $[0,\pi/2]$, hence on $\mathbb{C}$. At $\theta=\mathrm{i}s$, $s\in\R$, $\cos\theta=\cosh s$ and $\sin\theta=\mathrm{i}\sinh s$, so
\begin{align*}
  c\cosh(\xi_j\cosh s)\cos(\xi_k\sinh s)=c'\cosh(\xi'_j\cosh s)\cos(\xi'_k\sinh s).
\end{align*}
Take $s_n\defin\operatorname{arcsinh}(2\pi n/\xi_k)1_{\{\xi_k>0\}}+n1_{\{\xi_k=0\}}$, so $\cos(\xi_k\sinh s_n)=1$ and $|\cos|\leq1$ give $c\cosh(\xi_j\cosh s_n)\leq c'\cosh(\xi'_j\cosh s_n)$. Taking logarithms, dividing by $\cosh s_n$, and letting $n\to\infty$, with $t^{-1}\log\cosh(at)\to a$ as $t\to\infty$ for $a\geq0$, gives $\xi_j\leq\xi'_j$. Interchanging the parameters gives $\xi_j=\xi'_j$, for every $j$. The proof concludes from $\bxi=\kappa\bmu$.
\end{proof}

\begin{proof}[Proof of Proposition~\ref{prp:lik}]
Taking logarithms in \eqref{eq:absvmfxi}, $\partial_{\xi_j}\log\cosh(\xi_jx_j)=x_j\tanh(\xi_jx_j)$ gives the term $\bx_{\bxi}$. By Lemma~\ref{lem:even}, $\partial_{\bxi}\log c_{\mathrm{vMF},p}(\|\bxi\|)=-D_1(\|\bxi\|)\bxi=-A_p(\|\bxi\|)\bxi/\|\bxi\|$. For $\bxi=\kappa\bmu/\|\bmu\|$, $[\partial\bxi/\partial\bmu^\top,\ \partial\bxi/\partial\kappa]=\bN$ at $\bmu\in\Sp$, so the chain rule applied to the $\bxi$-score gives \eqref{eq:scoremukappa}.
\end{proof}

\begin{proof}[Proof of Theorem~\ref{thm:plateau}]
Let $\bZ\sim\mathrm{vMF}(\bmu_0,\kappa_0)$ and $\bX=|\bZ|$. By the strong law of large numbers and the monotonicity of $A_p$, $\hat{\kappa}_{\mathrm{vMF}}\to\kappa^*$ a.s., with $A_p(\kappa^*)=\|\mathrm{E}[\bX]\|$. By Jensen's inequality, strict as $Z_j$ takes both signs, $\mathrm{E}[X_j]=\mathrm{E}[|Z_j|]>|\mathrm{E}[Z_j]|$, so $\|\mathrm{E}[\bX]\|>\|\mathrm{E}[\bZ]\|=A_p(\kappa_0)$ by \eqref{eq:meanfold}, and $\kappa^*>\kappa_0$.

As $\kappa\to\infty$, $I_\nu(\kappa)=e^\kappa(2\pi\kappa)^{-1/2}\{1-(4\nu^2-1)/(8\kappa)+O(\kappa^{-2})\}$ \citep[Eqs.~10.40.1 and 10.17.1]{NIST:DLMF|SM}, which gives $A_p(\kappa)^2=1-(p-1)/\kappa+O(\kappa^{-2})$. For $\mu_{0j}=0$, the expansion of $I_\nu(\kappa)$ and Corollary~\ref{cor:mom} give $\mathrm{E}[X_j]^2=2/(\pi\kappa_0)+O(\kappa_0^{-2})$. For $\mu_{0j}>0$, taking expectations in $X_j=|Z_j|=Z_j+2\max(-Z_j,0)$ and using \eqref{eq:meanfold} gives $\mathrm{E}[X_j]-A_p(\kappa_0)\mu_{0j}=2\mathrm{E}[\max(-Z_j,0)]\leq2\Probs{Z_j<0}$. Since $\mu_{0j}>0$, $\Probs{Z_j<0}$ is exponentially small in $\kappa_0$ under \eqref{eq:vmf}. Hence $\|\mathrm{E}[\bX]\|^2=A_p(\kappa_0)^2+2k/(\pi\kappa_0)+O(\kappa_0^{-2})$. Expanding both sides of $A_p(\kappa^*)^2=\|\mathrm{E}[\bX]\|^2$, with $\kappa^*>\kappa_0$, gives $1-(p-1)/\kappa^*=1-(p-1-2k/\pi)/\kappa_0+O(\kappa_0^{-2})$, hence \eqref{eq:plateau}.
\end{proof}

\begin{proof}[Proof of Proposition~\ref{prp:fisher}]
The density and its first two $\bxi$-derivatives are uniformly bounded for $(\bx,\bxi)\in\Spp\times K$, for every compact $K\subset\Rpps$. Differentiating twice under the integral sign in $\int_{\Spp}f_{\mathrm{vMF}_+}(\bx;\bxi)\,\spm(\rd\bx)=1$ yields, for the score $\bpsi_{\bxi}(\bx)\defin\partial\log f_{\mathrm{vMF}_+}(\bx;\bxi)/\partial\bxi$,
\begin{align*}
  \mathrm{E}_{\bxi}[\bpsi_{\bxi}]=\zero,\qquad\mathrm{E}_{\bxi}\left[\frac{\partial\bpsi_{\bxi}}{\partial\bxi^\top}\right]=-\mathrm{E}_{\bxi}[\bpsi_{\bxi}\bpsi_{\bxi}^\top].
\end{align*}
As $\bpsi_{\bxi}(\bX)=\bX_{\bxi}-A_p(\kappa)\bmu$ by Proposition~\ref{prp:lik}, the first identity gives \eqref{eq:meanfold} and $\bcalI(\bxi)=\mathrm{Var}[\bX_{\bxi}]$. By \eqref{eq:condmean} and the law of total variance, $\mathrm{Var}[\bZ]=\mathrm{Var}[\bX_{\bxi}]+\mathrm{E}\big[\mathrm{Var}[\bZ\mid\bX]\big]$, yielding \eqref{eq:infodecomp}. Using the conditional distribution of the signs and independence, as stated before \eqref{eq:condmean}, $\mathrm{Var}[S_j\mid\bX]=1-\tanh^2(\xi_jX_j)=\operatorname{sech}^2(\xi_jX_j)$ and $\mathrm{Var}[\bZ\mid\bX]=\operatorname{diag}\{\bX^{\odot2}\odot\operatorname{sech}^2(\bxi\odot\bX)\}$, from which \eqref{eq:infoloss}~follows.

For $\mathrm{Var}[\bZ]$, Lemma~\ref{lem:even} gives $\mathrm{E}[\bZ\bZ^\top]=\{A_p(\kappa)/\kappa\}\bI_p+\kappa^2D_2(\kappa)\bmu\bmu^\top$, with $\kappa^2D_2(\kappa)=1-pA_p(\kappa)/\kappa$ by the Bessel recurrence. Subtracting $\mathrm{E}[\bZ]\mathrm{E}[\bZ]^\top=A_p(\kappa)^2\bmu\bmu^\top$ gives the stated form.

Positive definiteness of $\bcalI(\bxi)=\mathrm{Var}[\bX_{\bxi}]$ amounts to $\mathrm{Var}[\bw^\top\bX_{\bxi}]>0$ for every $\bw\neq\zero$. The density of $\bX$ is strictly positive on $\Spp$, so $\mathrm{Var}[\bw^\top\bX_{\bxi}]=0$ forces $\sum_{j=1}^pw_jx_j\tanh(\xi_jx_j)$ to equal a constant $a$ for all $\bx\in\Spp$. At the vertices $\be_j$ this gives $w_j=a/\tanh(\xi_j)$, and then at $p^{-1/2}\bone_p$, $a=a\sum_{j=1}^p\tanh(\xi_j/\sqrt{p})/\{\sqrt{p}\tanh(\xi_j)\}$, where each addend exceeds $1/p$ because $t\mapsto\tanh(t)/t$ is strictly decreasing on $(0,\infty)$. Hence $a=0$ and $\bw=\zero$. Finally, the score \eqref{eq:scoremukappa} is $\bN^\top\bpsi_{\bxi}$, whose covariance is $\bN^\top\bcalI(\bxi)\bN$.
\end{proof}

\begin{proof}[Proof of Corollary~\ref{cor:nonorth}]
Writing $\bP\defin\bI_p-\bmu\bmu^\top$, the block is $\kappa\bP\bcalI(\bxi)\bmu$, and $\bP\mathrm{Var}[\bZ]\bmu=\zero$ by the form of $\mathrm{Var}[\bZ]$ in Proposition~\ref{prp:fisher}, so the block equals $-\kappa\bP\bD(\bxi)\bmu$. It vanishes exactly when $\bD(\bxi)\bmu$ is proportional to $\bmu$, that is, since $\bmu\in\Spps$, when the diagonal of $\bD(\bxi)$ is constant. For $\bmu=p^{-1/2}\bone_p$ the coordinates of $\bX$ are exchangeable, so it is.
\end{proof}

\begin{proof}[Proof of Theorem~\ref{thm:clt}]
On the open set $\Rpps$, $\bpsi_{\bxi}(\bx)$ is smooth in $(\bx,\bxi)$, so it and its first two $\bxi$-derivatives are bounded on $\Spp\times K$ for a compact neighborhood $K\subset\Rpps$ of $\bxi_0$. Hence, $\mathrm{E}_{\bxi_0}[\|\bpsi_{\bxi_0}\|^2]<\infty$, and the second-order partial derivatives of $\bpsi_{\bxi}$ are dominated on $K$ by a constant. The proof of Proposition~\ref{prp:fisher} gives $\mathrm{E}_{\bxi_0}[\bpsi_{\bxi_0}]=\zero$ and the nonsingular $\mathrm{E}_{\bxi_0}[\partial\bpsi_{\bxi_0}/\partial\bxi^\top]=-\bcalI(\bxi_0)$. These are the conditions of \citet[Theorems~5.41--5.42]{vanderVaart1998|SM}, under which, with probability tending to one, there exist a root of the likelihood equations and a consistent sequence of such roots $\hat{\bxi}_n$ satisfying
\begin{align*}
  \sqrt{n}(\hat{\bxi}_n-\bxi_0)=\bcalI(\bxi_0)^{-1}n^{-1/2}\sum_{i=1}^n\bpsi_{\bxi_0}(\bX_i)+o_{\mathrm{P}}(1)\xrightarrow{d}\mathcal{N}_p\{\zero,\bcalI(\bxi_0)^{-1}\}.
\end{align*}
For $\bphi(\bxi)\defin(\bxi^\top\bB_{\bmu_0}/\|\bxi\|,\|\bxi\|)^\top$, the Jacobian is $\partial\bphi(\bxi_0)/\partial\bxi^\top=[\bB_{\bmu_0}/\kappa_0,\ \bmu_0]^\top=\bM^{-1}$, with $\bM$ as in Theorem~\ref{thm:clt}, since $\bM^\top\bM=\operatorname{diag}(\kappa_0^2\bI_{p-1},1)$. The delta method gives covariance $\{\bM^\top\bcalI(\bxi_0)\bM\}^{-1}=\bcalI_{\bmu_0}^{-1}$.
\end{proof}

\begin{proof}[Proof of Proposition~\ref{prp:marg}]
Consider \eqref{eq:tannorm} about $\be_j$, with $\bB_{\be_j}$ the identity matrix without its $j$th column, so that $t=x_j\in[0,1]$ and $\bga\in\mathbb{S}^{p-2}_+$. Substitution in \eqref{eq:absvmf2} and Lemma~\ref{lem:cosh}, with $\ba=\kappa(1-t^2)^{1/2}\bB_{\be_j}^\top\bmu$ and $\|\ba\|=\kappa\{(1-\mu_j^2)(1-t^2)\}^{1/2}$, give \eqref{eq:margone}.

Applying \eqref{eq:tannorm} again to $\bga$ about $\be_k$ gives, with $s=x_j$ and $t=x_k$, $\spm(\rd\bx)=(1-s^2-t^2)^{(p-4)/2}\,\rd s\,\rd t\,\sigma_{p-3}(\rd\bga)$. Lemma~\ref{lem:cosh} then yields \eqref{eq:margtwo}.
\end{proof}

\begin{proof}[Proof of Corollary~\ref{cor:mom}]
By Proposition~\ref{prp:marg}, $\mathrm{E}[X_j]=\int_0^1tf_{X_j}(t)\,\rd t$, the stated integral. For $0\leq\mu_j<1$ and $\kappa>0$, expanding $c_{\mathrm{vMF},p-1}$ gives the Bessel form
\begin{align}
  \mathrm{E}[X_j]=&\;2(2\pi)^{(p-1)/2}c_{\mathrm{vMF},p}(\kappa)\kappa^{-(p-3)/2}(1-\mu_j^2)^{-(p-3)/4}\nonumber\\
  &\times\int_0^1t\cosh(\kappa\mu_jt)(1-t^2)^{(p-3)/4}I_{(p-3)/2}\big(\kappa\{(1-\mu_j^2)(1-t^2)\}^{1/2}\big)\,\rd t.\label{eq:pvmfcosh}
\end{align}
If $\mu_j=0$ and $\kappa>0$, \eqref{eq:pvmfcosh} and the substitution $u=(1-t^2)^{1/2}$ reduce it to
\begin{align*}
  \mathrm{E}[X_j]=2(2\pi)^{(p-1)/2}c_{\mathrm{vMF},p}(\kappa)\kappa^{-(p-3)/2}\int_0^1u^{(p-1)/2}I_{(p-3)/2}(\kappa u)\,\rd u,
\end{align*}
with $\int_0^1u^{\nu+1}I_\nu(\kappa u)\,\rd u=I_{\nu+1}(\kappa)/\kappa$ for $\nu>-1$, by $\rd\{u^{\nu+1}I_{\nu+1}(u)\}/\rd u=u^{\nu+1}I_\nu(u)$ \citep[Eq.~10.29.4]{NIST:DLMF|SM}. Substituting $c_{\mathrm{vMF},p}(\kappa)$ gives the stated ratio, whose $\kappa\to0$ limit is the gamma ratio.
\end{proof}

\begin{proof}[Proof of Proposition~\ref{prp:secondmom}]
For $\kappa>0$, abbreviate $D_m(\kappa)$ of Lemma~\ref{lem:even} to $D_m$. The recurrence $I_{\nu-1}(\kappa)-I_{\nu+1}(\kappa)=(2\nu/\kappa)I_\nu(\kappa)$ \citep[Eq.~10.29.1]{NIST:DLMF|SM} for $\nu=p/2-1+m$ yields $D_{m+1}=\kappa^{-2}\{D_{m-1}-(p+2m-2)D_m\}$. From $D_0=1$ and $D_1=\lambda_\kappa/p$, this gives $D_2=\gamma_\kappa/\{p(p+2)\}$, $\kappa^2D_3=(\lambda_\kappa-\gamma_\kappa)/p$, and $\kappa^4D_4=\eta_\kappa$, which, substituted with $\xi_j=\kappa\mu_j$ in the even moments of Lemma~\ref{lem:even}, give the stated $\mathrm{E}[X_j^2]$, $\mathrm{E}[X_j^4]$, and $\mathrm{E}[X_j^2X_k^2]$.

Since $D_m>0$ on $\R_{++}$, $\lambda_\kappa$, $\gamma_\kappa$, $\lambda_\kappa-\gamma_\kappa$, and $\eta_\kappa$ are positive. The recurrences then give $\lambda_\kappa=1-\kappa^2D_2<1$ and $\eta_\kappa<1-\lambda_\kappa<1$. As $\kappa\to0$, $I_\nu(\kappa)\sim(\kappa/2)^\nu/\Gamma(\nu+1)$ \citep[Eq.~10.30.1]{NIST:DLMF|SM} gives $D_m\to\Gamma(p/2)/\{2^m\Gamma(p/2+m)\}$, so $\lambda_\kappa=pD_1\to1$, $\gamma_\kappa=p(p+2)D_2\to1$, and $\eta_\kappa=\kappa^4D_4\to0$, and the case $\kappa=0$ follows by continuity. As $\kappa\to\infty$, $A_p(\kappa)=\|\mathrm{E}[\bZ]\|\leq1$, with $\bZ\sim\mathrm{vMF}(\bmu,\kappa)$, gives $\lambda_\kappa\leq p/\kappa\to0$ and $\gamma_\kappa<p(p+2)/\kappa^2\to0$, hence $\eta_\kappa\to1$.

For $p\geq3$, the displayed $\mathrm{E}[X_jX_k]$ is $\int\int st\,f_{X_j,X_k}(s,t)\,\rd t\,\rd s$ with \eqref{eq:margtwo}.
\end{proof}

\begin{proof}[Proof of Proposition~\ref{prp:mode}]
Let $\bmm$ be a maximizer of $g$ over (the compact) $\Spp$. We first characterize $r_j$, then prove \ref{it:modecomp} for $\bmm$, and finally deduce \ref{it:modeunique} and \ref{it:modeactive} from it.

Let $\varphi_j(r)\defin\xi_j\tanh(\xi_jr)/r$ for $r>0$ and $\varphi_j(0)\defin\xi_j^2$ by continuity. Then $\xi_j\tanh(\xi_jr)=r\varphi_j(r)$ for $r\geq0$. The function $\varphi_j$ is strictly decreasing from $\varphi_j(0)=\xi_j^2$ to $\varphi_j(\infty)=0$ if $\xi_j>0$. Hence, for $\lambda>0$, $\varphi_j(r)=\lambda$ has a single positive root if and only if $\xi_j^2>\lambda$, which is $r_j(\lambda)$; otherwise, $r_j(\lambda)=0$, as $r=0$ is always a root. Thus, $r_j$ is nonincreasing, and strictly decreasing on $(0,\xi_j^2)$.

For \ref{it:modecomp}, write $g(\bx)=\sum_{i=1}^ph_i(x_i^2)$, where $h_i(y)\defin\log\cosh(\xi_i\sqrt{y})$ and $h_i'(y)=\varphi_i(\sqrt{y})/2$. Let $j\neq k$ with $m_k>0$. For $0<\varepsilon\leq m_k^2$, $\bx_\varepsilon\defin\{\bmm^{\odot2}+\varepsilon(\be_j-\be_k)\}^{\odot1/2}\in\Spp$, so $0\geq\{g(\bx_\varepsilon)-g(\bmm)\}/\varepsilon\to\{\varphi_j(m_j)-\varphi_k(m_k)\}/2$ as $\varepsilon\to0^+$. Hence, $\varphi_k(m_k)=c\defin\max_i\varphi_i(m_i)$ whenever $m_k>0$, so $\nabla g(\bmm)=c\,\bmm$ by \eqref{eq:g}, as $\xi_i\tanh(\xi_im_i)=m_i\varphi_i(m_i)$, and $\lambda_{\bmm}=c$. For $j^*$ with $\xi_{j^*}=\xi_{\max}$, as $\varphi_{j^*}$ is decreasing and $m_{j^*}\leq1$, $\lambda_{\bmm}\geq\varphi_{j^*}(m_{j^*})\geq\varphi_{j^*}(1)=\xi_{\max}\tanh\xi_{\max}>0$. Now, if $m_j>0$, then $\varphi_j(m_j)=c$, so $m_j$ is the positive root of $\varphi_j(r)=\lambda_{\bmm}$, and if $m_j=0$, then $\xi_j^2=\varphi_j(0)\leq\lambda_{\bmm}$, so $r_j(\lambda_{\bmm})=0$. Then, $m_j=r_j(\lambda_{\bmm})$ for all $j$, and $S(\lambda)\defin\sum_{j=1}^pr_j(\lambda)^2$ satisfies $S(\lambda_{\bmm})=\|\bmm\|^2=1$. As $r_{j^*}$ is strictly decreasing on $(0,\xi_{\max}^2)$ and the other $r_j$ are nonincreasing, $S$ is strictly decreasing on $(0,\xi_{\max}^2)$, and $S(\lambda)=0$ for $\lambda\geq\xi_{\max}^2$. Therefore, $\lambda_{\bmm}<\xi_{\max}^2$ is the unique root of $S(\lambda)=1$.

Since $S$ does not involve $\bmm$, all maximizers of $g$ have the same $\lambda_{\bmm}$ and, by \ref{it:modecomp}, coincide, which proves \ref{it:modeunique}. Finally, \ref{it:modeactive} follows from \ref{it:modecomp}, as $r_j(\lambda)>0$ if and only if $\xi_j^2>\lambda$.
\end{proof}

\begin{proof}[Proof of Proposition~\ref{prp:hdrs}]
As $f_{\mathrm{vMF}_+}(\bx;\bxi)\propto e^{g(\bx)}$ and $f_{\mathrm{vMF}}(\bz;\bxi)\propto e^{\kappa\bmu^\top\bz}$, \eqref{eq:region} and $C_\alpha$ in \ref{it:levelcap} follow since $g(\bX)$ and $\bmu^\top\bZ$ have continuous distributions. Applying \eqref{eq:tannorm} about $\bmu$ gives the density of $\bmu^\top\bZ$. As $\bX$ and $|\bZ|$ have the same distribution, evenness of $g$ gives \ref{it:levelquant}.

For \ref{it:levelcapiff}, if $\bmu=\be_j$, then $g(\bx)=\log\cosh(\kappa x_j)$ increases with $\bmu^\top\bx=x_j$, so every region is a cap. Conversely, suppose that every region is a cap. Then $g$ is constant on the boundaries of the caps, that is, $g(\bx)=F(\bmu^\top\bx)$ for some differentiable $F$. Take $\mu_i>0$ and $\bx$ in the face $\{x_i=0\}$ of $\Spp$. Differentiating $g(\cos\varepsilon\,\bx+\sin\varepsilon\,\be_i)=F\{\bmu^\top(\cos\varepsilon\,\bx+\sin\varepsilon\,\be_i)\}$ at $\varepsilon=0$ gives $\partial g(\bx)/\partial x_i=0$ by \eqref{eq:g}, hence $F'(\bmu^\top\bx)\mu_i=0$, and then $F'(\bmu^\top\bx)=0$ and $g$ is constant on the face. There, $g$ is \eqref{eq:g} on $\mathbb{S}^{p-2}_+$ with parameter $(\xi_j)_{j\neq i}$, so the corresponding density \eqref{eq:absvmfxi} is constant, hence that of $\mathrm{vMF}_+(\zero)$, and Proposition~\ref{prp:identif} gives $\xi_j=0$ for all $j\neq i$, that is, $\bmu=\be_i$.
\end{proof}

\begin{proof}[Proof of Proposition~\ref{prp:inner}]
By \eqref{eq:absvmfxi} and the identity $\cosh a\cosh b=\{\cosh(a+b)+\cosh(a-b)\}/2$,
\begin{align*}
  f_1(\bx)f_2(\bx)=2^pc_{\mathrm{vMF},p}(\kappa_1)c_{\mathrm{vMF},p}(\kappa_2)\sum_{\be\in\{-1,1\}^p}\prod_{j=1}^p\cosh\{(\xi_{1j}+e_j\xi_{2j})x_j\},
\end{align*}
and integrating term by term with Lemma~\ref{lem:cosh} gives \eqref{eq:innersum}.

For \eqref{eq:innerint}, Schl\"afli's integral \citep[Eqs.~10.9.19 and 10.27.6]{NIST:DLMF|SM} expresses the modified Bessel function of the first kind as a contour integral. (Unlike the real integral representation of $I_{p/2-1}$ in \citet[Eq.~10.32.2]{NIST:DLMF|SM}, \eqref{eq:contour} features $\kappa^2$ in the exponent.) This gives, for $\kappa\geq0$ (for $\kappa=0$ by~continuity),
\begin{align}
  \{c_{\mathrm{vMF},p}(\kappa)\}^{-1}=(2\pi)^{p/2}\kappa^{-(p/2-1)}I_{p/2-1}(\kappa)=\frac{\pi^{p/2-1}}{\mathrm{i}}\int_{\mathcal{C}}t^{-p/2}\exp\Big(t+\frac{\kappa^2}{4t}\Big)\,\rd t,\label{eq:contour}
\end{align}
with $\mathcal{C}$ a simple loop contour from $-\infty$ around the origin and $t^{-p/2}$ taking its principal value at the intersection with the positive real axis.

Substituting \eqref{eq:contour} with $\kappa=\|\bxi_1+\be\odot\bxi_2\|$ in \eqref{eq:innersum}, and using $\|\bxi_1+\be\odot\bxi_2\|^2=\kappa_1^2+\kappa_2^2+2\be^\top(\bxi_1\odot\bxi_2)$, so that $\sum_{\be\in\{-1,1\}^p}\exp\{\|\bxi_1+\be\odot\bxi_2\|^2/(4t)\}=2^p\exp\{(\kappa_1^2+\kappa_2^2)/(4t)\}\prod_{j=1}^p\cosh\{\xi_{1j}\xi_{2j}/(2t)\}=2^pe^{-t}G(t)$, we get
\begin{align*}
  \langle f_1,f_2\rangle=&\;2^p\pi^{p/2-1}c_{\mathrm{vMF},p}(\kappa_1)c_{\mathrm{vMF},p}(\kappa_2)\mathrm{i}^{-1}\int_{\mathcal{C}}t^{-p/2}G(t)\,\rd t\\
  =&\;2^{p+1}\pi^{p/2-1}\tau^{1-p/2}c_{\mathrm{vMF},p}(\kappa_1)c_{\mathrm{vMF},p}(\kappa_2)\int_{-\infty}^{\infty}h(u)\,\rd u,\qquad h(u)\defin w^{1-p}G(\tau w^2),
\end{align*}
with the second equality by taking $\mathcal{C}=\{\tau w^2:u\in\R\}$, with $w\defin1+\mathrm{i}u$ and $\tau>0$, a parabola encircling the origin counterclockwise, on which $\rd t=2\tau\mathrm{i}w\,\rd u$ and $t^{-p/2}=\tau^{-p/2}w^{-p}$.

Finally, $h(-u)=\overline{h(u)}$, since $w(-u)=\overline{w(u)}$ and $G(\bar{t})=\overline{G(t)}$, as $G$ involves exponentials with real parameters, and $\exp(\bar{z})=\overline{\exp(z)}$. Therefore, $\int_{-\infty}^{\infty}h(u)\,\rd u=\int_0^\infty\{h(u)+\overline{h(u)}\}\,\rd u=2\int_0^\infty\mathrm{Re}\{h(u)\}\,\rd u$, which gives \eqref{eq:innerint}.

The bound on the integrand follows, for $t=\tau w^2$, from $|e^z|=e^{\mathrm{Re}(z)}$, $|\cosh z|\leq\cosh\{\mathrm{Re}(z)\}$, $|w|\geq1$, $\mathrm{Re}(t)=\tau(1-u^2)$, and $|\mathrm{Re}(1/t)|\leq|1/t|=1/(\tau|w|^2)\leq1/\tau$:
\begin{align*}
  |w^{1-p}G(\tau w^2)|=&\;|w|^{1-p}\exp\Big\{\mathrm{Re}(t)+\frac{(\kappa_1^2+\kappa_2^2)\mathrm{Re}(1/t)}{4}\Big\}\prod_{j=1}^p\Big|\cosh\Big(\frac{\xi_{1j}\xi_{2j}}{2t}\Big)\Big|\\
  \leq&\;\exp\Big\{\tau(1-u^2)+\frac{\kappa_1^2+\kappa_2^2}{4\tau}\Big\}\prod_{j=1}^p\cosh\Big(\frac{\xi_{1j}\xi_{2j}}{2\tau}\Big)=e^{-\tau u^2}G(\tau).
\end{align*}
\end{proof}

\begin{proof}[Proof of Proposition~\ref{prp:kl}]
By \eqref{eq:logdens}, $\log\{f_1(\bX_1)/f_2(\bX_1)\}=\log\{c_{\mathrm{vMF},p}(\kappa_1)/c_{\mathrm{vMF},p}(\kappa_2)\}+(\bxi_1-\bxi_2)^\top\bX_1+\sum_{j=1}^p\{\mathrm{sfp}(-2\xi_{1j}X_{1j})-\mathrm{sfp}(-2\xi_{2j}X_{1j})\}$. Taking expectations gives \eqref{eq:kl}.
\end{proof}

\begin{proof}[Proof of Proposition~\ref{prp:simplex}]
By \eqref{eq:spheresimplex} in Lemma~\ref{lem:ball}, $\bY=\bX^{\odot2}$ has density
\begin{align*}
  \frac{f_{\mathrm{vMF}_+}(\sqrt{\by};\bmu,\kappa)}{2^{p-1}\prod_{j=1}^p\sqrt{y_j}}
\end{align*}
with respect to $\lambda_{p-1}$, which is \eqref{eq:simplex} by \eqref{eq:absvmf2}.
\end{proof}

\begin{proof}[Proof of Proposition~\ref{prp:scoretest}]
Let $\bY\defin\bX^{\odot2}$ and $\bnu=\bxi^{\odot2}$, so that $\kappa^2=\bone_p^\top\bnu$ and $H_0:\kappa=0$ is equivalent to $H_0:\bnu=\zero$. The score $\bU(\bx)$ at $\bnu=\zero$ is defined by the expansion
\begin{align}
  \log f_{\mathrm{vMF}_+}(\bx;\bnu)=\log f_{\mathrm{vMF}_+}(\bx;\zero)+\bnu^\top\bU(\bx)+o(\|\bnu\|),\label{eq:scoreexp}
\end{align}
as $\bnu\to\zero$ in $\Rpp$. With $\bar{\bU}\defin n^{-1}\sum_{i=1}^n\bU(\bX_i)$, the Rao score statistic for $H_0$ \citep[Section~12.4.3]{Lehmann2005|SM} is $R_n\defin n\bar{\bU}^\top\mathrm{Var}_0[\bU(\bX)]^+\bar{\bU}$, with $\mathrm{Var}_0[\bU(\bX)]^+$ the Moore--Penrose inverse of $\mathrm{Var}_0[\bU(\bX)]$.

We now derive \eqref{eq:scoreexp}. First, we consider \eqref{eq:absvmfxi}. Second, we make two expansions as $\bnu\to\zero^+$. On the one hand, $\log\cosh(u)=u^2/2+O(u^4)$ as $u\to0$. On the other hand, Lemma~\ref{lem:even} gives $\rd\log c_{\mathrm{vMF},p}(\kappa)/\rd\kappa=-\kappa D_1(\kappa)=-\kappa\lambda_\kappa/p$ for $\kappa>0$, so, as $\lambda_\kappa\to1$ by Proposition~\ref{prp:secondmom} and $c_{\mathrm{vMF},p}(0)=1/\omega_{p-1}$, $\log c_{\mathrm{vMF},p}(\kappa)=-\log\omega_{p-1}-\kappa^2/(2p)+o(\kappa^2)$ as $\kappa\to0^+$. These arguments give
\begin{align*}
  \log f_{\mathrm{vMF}_+}(\bx;\bnu)=&\;\log\{2^pc_{\mathrm{vMF},p}(\kappa)\}+\sum_{j=1}^p\log\cosh(\sqrt{\nu_j}x_j)\\
  =&\;\log\frac{2^p}{\omega_{p-1}}+\frac{1}{2}\bnu^\top(\bx^{\odot2}-p^{-1}\bone_p)+o(\|\bnu\|)
\end{align*}
as $\bnu\to\zero^+$. The first addend is $\log f_{\mathrm{vMF}_+}(\bx;\zero)$. Thus $\bU(\bx)=(\bx^{\odot2}-p^{-1}\bone_p)/2$ and $\bar{\bU}=(\bar{\bY}-p^{-1}\bone_p)/2$.

Under $H_0$, Proposition~\ref{prp:secondmom} with $\kappa=0$ gives $\mathrm{E}_0[Y_j]=1/p$, $\mathrm{E}_0[Y_j^2]=3/\{p(p+2)\}$, and $\mathrm{E}_0[Y_jY_k]=1/\{p(p+2)\}$ for $j\neq k$, so, with $\bP\defin\bI_p-p^{-1}\bone_p\bone_p^\top$,
\begin{align*}
  \mathrm{Var}_0[\bU(\bX)]=\frac{\mathrm{Var}_0[\bY]}{4}=\frac{1}{2p(p+2)}\bP,\qquad\mathrm{Var}_0[\bU(\bX)]^+=2p(p+2)\bP.
\end{align*}
Since $\bone_p^\top\bY=\|\bX\|^2=1$ gives $\bP\bar{\bU}=\bar{\bU}$, $R_n=2p(p+2)n\|\bar{\bU}\|^2=T_n$. Finally, under $H_0$, the central limit theorem gives $\{2p(p+2)n\}^{1/2}\bar{\bU}\xrightarrow{d}\mathcal{N}_p(\zero,\bP)$, so $T_n\xrightarrow{d}\chi^2_{p-1}$ by \citet[Lemma~17.1]{vanderVaart1998|SM}, as $\bP$ has $p-1$ unit eigenvalues and one zero eigenvalue.
\end{proof}

% \bibliographystyle{apalike}
% \bibliography{DirectionalStats,no-DirectionalStats,SM}

\begin{thebibliography}{}

\bibitem[Aitchison, 1986]{aitchison1986compositional}
Aitchison, J. (1986).
\newblock {\em The Statistical Analysis of Compositional Data}, volume~25 of
  {\em Monographs on Statistics and Applied Probability}.
\newblock Chapman \& Hall, London.

\bibitem[Banerjee et~al., 2005]{Banerjee2005}
Banerjee, A., Dhillon, I.~S., Ghosh, J., and Sra, S. (2005).
\newblock Clustering on the unit hypersphere using von {M}ises-{F}isher
  distributions.
\newblock {\em J. Mach. Learn. Res.}, 6(46):1345--1382.

\bibitem[Calle et~al., 2024]{Coda4microbiomePkg}
Calle, M., Susin, T., and Pujolassos, M. (2024).
\newblock {\em {coda4microbiome}: Compositional Data Analysis for Microbiome
  Studies}.
\newblock {R} package version 0.2.4.

\bibitem[Carlson, 2021]{ArchdataPkg}
Carlson, D.~L. (2021).
\newblock {\em {archdata}: Example Datasets from Archaeological Research}.
\newblock {R} package version 1.2-1.

\bibitem[Dray et~al., 2026]{Ade4Pkg}
Dray, S., Dufour, A.-B., and Thioulouse, J. (2026).
\newblock {\em {ade4}: Analysis of Ecological Data: Exploratory and {E}uclidean
  Methods in Environmental Sciences}.
\newblock {R} package version 1.7-24.

\bibitem[Figueiredo and Figueiredo, 2025]{figueiredo2025folded}
Figueiredo, A. and Figueiredo, F. (2025).
\newblock Classification for a folded von {M}ises--{F}isher distribution.
\newblock {\em Res. Stat.}, 3(1):2552453.

\bibitem[Filzmoser, 2026]{MvoutlierPkg}
Filzmoser, P. (2026).
\newblock {\em {mvoutlier}: Multivariate Outlier Detection Based on Robust
  Methods}.
\newblock {R} package version 2.1.4.

\bibitem[Geneyro and {N\'u\~{n}ez-Antonio}, 2024]{Geneyro2024PositiveOrthant}
Geneyro, E. and {N\'u\~{n}ez-Antonio}, G. (2024).
\newblock A {B}ayesian nonparametric model for bounded directional data on the
  positive orthant of the unit sphere.
\newblock {\em J. Appl. Stat.}, 51(4):721--739.

\bibitem[Harris, 2024]{harris2024positive}
Harris, J. (2024).
\newblock The positive von {M}ises--{F}isher distribution.
\newblock Master's thesis, Texas A\&M University--Corpus Christi.

\bibitem[Hornik et~al., 2012]{Hornik2012}
Hornik, K., Feinerer, I., Kober, M., and Buchta, C. (2012).
\newblock Spherical {$k$}-means clustering.
\newblock {\em J. Stat. Softw.}, 50(10):1--22.

\bibitem[Hornik and Gr\"un, 2014]{Hornik2014}
Hornik, K. and Gr\"un, B. (2014).
\newblock {movMF}: an {R} package for fitting mixtures of von {M}ises-{F}isher
  distributions.
\newblock {\em J. Stat. Softw.}, 58(10):1--31.

\bibitem[Hyndman, 1996]{Hyndman1996}
Hyndman, R.~J. (1996).
\newblock Computing and graphing highest density regions.
\newblock {\em Am. Stat.}, 50(2):120--126.

\bibitem[Karypis, 2003]{Karypis2003}
Karypis, G. (2003).
\newblock {CLUTO}: A clustering toolkit.
\newblock Technical Report 02-017, Department of Computer Science, University
  of Minnesota.

\bibitem[Lahti and Shetty, 2025]{MicrobiomePkg}
Lahti, L. and Shetty, S. (2025).
\newblock {\em {microbiome}: Microbiome Analytics}.
\newblock {R} package version 1.32.0.

\bibitem[Lei et~al., 2015]{Lei2015}
Lei, J., Rinaldo, A., and Wasserman, L. (2015).
\newblock A conformal prediction approach to explore functional data.
\newblock {\em Ann. Math. Artif. Intell.}, 74(1--2):29--43.

\bibitem[Lei et~al., 2013]{Lei2013}
Lei, J., Robins, J., and Wasserman, L. (2013).
\newblock Distribution-free prediction sets.
\newblock {\em J. Am. Stat. Assoc.}, 108(501):278--287.

\bibitem[Li et~al., 2023]{Li2023a}
Li, B., Yoon, C., and Ahn, J. (2023).
\newblock Reproducing kernels and new approaches in compositional data
  analysis.
\newblock {\em J. Mach. Learn. Res.}, 24(327):1--34.

\bibitem[Louis, 1982]{Louis1982}
Louis, T.~A. (1982).
\newblock Finding the observed information matrix when using the {EM}
  algorithm.
\newblock {\em J. R. Stat. Soc. Ser. B Methodol.}, 44(2):226--233.

\bibitem[Mardia and Jupp, 1999]{Mardia1999a}
Mardia, K.~V. and Jupp, P.~E. (1999).
\newblock {\em Directional Statistics}.
\newblock Wiley Series in Probability and Statistics. Wiley, Chichester.

\bibitem[McMurdie and Holmes, 2026]{PhyloseqPkg}
McMurdie, P.~J. and Holmes, S. (2026).
\newblock {\em {phyloseq}: Handling and Analysis of High-Throughput Microbiome
  Census Data}.
\newblock {R} package version 1.54.2.

\bibitem[Menardi and Azzalini, 2022]{PdfClusterPkg}
Menardi, G. and Azzalini, A. (2022).
\newblock {\em {pdfCluster}: Cluster Analysis via Nonparametric Density
  Estimation}.
\newblock {R} package version 1.0-4.

\bibitem[Palarea-Albaladejo and Mart\'in-Fern\'andez, 2026]{ZCompositionsPkg}
Palarea-Albaladejo, J. and Mart\'in-Fern\'andez, J.~A. (2026).
\newblock {\em {zCompositions}: Treatment of Zeros, Left-Censored and Missing
  Values in Compositional Data Sets}.
\newblock {R} package version 1.6.2.

\bibitem[Pukkila and Rao, 1988]{Pukkila1988}
Pukkila, T.~M. and Rao, C.~R. (1988).
\newblock Pattern recognition based on scale invariant discriminant functions.
\newblock {\em Inf. Sci.}, 45(3):379--389.

\bibitem[Scealy and Welsh, 2011]{Scealy2011}
Scealy, J.~L. and Welsh, A.~H. (2011).
\newblock Regression for compositional data by using distributions defined on
  the hypersphere.
\newblock {\em J. R. Stat. Soc. Ser. B Stat. Methodol.}, 73(3):351--375.

\bibitem[Scealy and Welsh, 2014]{Scealy2014a}
Scealy, J.~L. and Welsh, A.~H. (2014).
\newblock Fitting {K}ent models to compositional data with small concentration.
\newblock {\em Stat. Comput.}, 24(2):165--179.

\bibitem[Scealy and Wood, 2023]{Scealy2023}
Scealy, J.~L. and Wood, A. T.~A. (2023).
\newblock Score matching for compositional distributions.
\newblock {\em J. Am. Stat. Assoc.}, 118(543):1811--1823.

\bibitem[Self and Liang, 1987]{Self1987}
Self, S.~G. and Liang, K.-Y. (1987).
\newblock Asymptotic properties of maximum likelihood estimators and likelihood
  ratio tests under nonstandard conditions.
\newblock {\em J. Am. Stat. Assoc.}, 82(398):605--610.

\bibitem[Simpson and Oksanen, 2025]{AnaloguePkg}
Simpson, G.~L. and Oksanen, J. (2025).
\newblock {\em {analogue}: Analogue and Weighted Averaging Methods for
  Palaeoecology}.
\newblock {R} package version 0.18.1.

\bibitem[Templ et~al., 2026]{RobCompositionsPkg}
Templ, M., Hron, K., and Filzmoser, P. (2026).
\newblock {\em {robCompositions}: Compositional Data Analysis}.
\newblock {R} package version 2.6.0.

\bibitem[van~den Boogaart et~al., 2025]{CompositionsPkg}
van~den Boogaart, K.~G., Tolosana-Delgado, R., and Bren, M. (2025).
\newblock {\em {compositions}: Compositional Data Analysis}.
\newblock {R} package version 2.0-9.

\bibitem[Yoon et~al., 2025]{Yoon2025}
Yoon, C., Choi, H., and Ahn, J. (2025).
\newblock Kernel density estimation for compositional data with zeros via
  hypersphere mapping.
\newblock {\em Comput. Stat. Data Anal.}, 212:108249.

\end{thebibliography}

\begin{thebibliography}{1}

\bibitem[{DLMF}, 2026]{NIST:DLMF|SM}
{DLMF} (2026).
\newblock {\it NIST Digital Library of Mathematical Functions}.
\newblock https://dlmf.nist.gov/, Release 1.2.8 of 2026-09-15.
\newblock F.~W.~J. Olver, A.~B. {Olde Daalhuis}, D.~W. Lozier, B.~I. Schneider,
  R.~F. Boisvert, C.~W. Clark, B.~R. Miller, B.~V. Saunders, H.~S. Cohl, and
  M.~A. McClain, eds.

\bibitem[Garc\'ia-Portugu\'es et~al., 2013]{Garcia-Portugues2013b|SM}
Garc\'ia-Portugu\'es, E., Crujeiras, R.~M., and Gonz\'alez-Manteiga, W. (2013).
\newblock Kernel density estimation for directional-linear data.
\newblock {\em J. Multivar. Anal.}, 121:152--175.

\bibitem[Lehmann and Romano, 2005]{Lehmann2005|SM}
Lehmann, E.~L. and Romano, J.~P. (2005).
\newblock {\em Testing Statistical Hypotheses}.
\newblock Springer Texts in Statistics. Springer, New York, third edition.

\bibitem[van~der Vaart, 1998]{vanderVaart1998|SM}
van~der Vaart, A.~W. (1998).
\newblock {\em Asymptotic Statistics}.
\newblock Cambridge Series in Statistical and Probabilistic Mathematics.
  Cambridge University Press, Cambridge.

\end{thebibliography}

\fi

\end{document}